\documentclass{article}

\usepackage{geometry}
\usepackage{amsmath}
\usepackage{amssymb}
\usepackage[utf8]{inputenc}
\usepackage{graphicx}
\usepackage{mathtools}
\usepackage[english]{babel}

\usepackage{algorithm}
\usepackage{algpseudocode}
\usepackage{caption}
\usepackage{biblatex}
\usepackage{pgfplots}
\usepackage{pgfplotstable}
\pgfplotsset{compat=1.18}
\usepgfplotslibrary{groupplots}

\usepackage{parskip}

\usepackage{amsthm}
\newtheorem{remark}{Remark}

\usepackage{etoolbox}
\makeatletter
\AtBeginDocument{\patchcmd\deferred@thm@head{\addvspace{-\parskip}}{}{}{}}
\makeatother

\usepackage{hyperref}

\definecolor{ferngreen}{HTML}{56641a}
\definecolor{perfumepurple}{HTML}{c0affb}
\definecolor{apricotorange}{HTML}{e6a176}
\definecolor{orientblue}{HTML}{00678a}
\definecolor{winered}{HTML}{984464}
\definecolor{downygreen}{HTML}{5eccab}

\title{ARC-MLMC: A multilevel asymptotic-preserving Monte Carlo method for linear kinetic transport equations}
\author{Thijs Steel, Arne Bouillon}

\newcommand*{\E}{{\mathbb{E}}}
\newcommand*{\Var}{{\mathrm{Var}}}

\usepackage[normalem]{ulem}
\begin{document}
\maketitle

\begin{abstract}
    We present an asymptotic-preserving Monte Carlo method for simulating kinetic transport equations with linear collision operators: Artificially Reduced Collisionality Monte Carlo (ARC-MC). A standard Monte Carlo approach simulates each individual collision, which can be prohibitively expensive in applications such as simulating neutral particles in a high-density plasma. Our method is based on combining the effects of multiple collision events into a single artificial event. The main novelty of ARC-MC compared to similar schemes such as KDMC is a new way to derive the dynamics of this single event based on the gamma distribution. The approximation error of these new dynamics is significantly lower than in other schemes, often by an order of magnitude, for a comparable computational cost. We additionally incorporate our method into a multilevel Monte Carlo scheme (ARC-MLMC). Numerical experiments confirm that the multilevel approach produces results consistent with the true dynamics at a potentially lower computational cost.
\end{abstract}
\section{Introduction}

This paper focuses on the simulation of neutral particles in a high-density plasma, which can be modeled using the kinetic transport equation \cite{lapeyre1998methodes}
\begin{align}\label{eq:boltzmann}
    \underbrace{\partial_t f(x,v,t)}_{\text{transient}} 
    + \underbrace{v \cdot \nabla f(x,v,t)}_{\text{transport}} &= \underbrace{Q(f(x,v,t))}_{\text{collision operator}},
\end{align}
where $f(x,v,t)$ is the particle density function depending on position $x\in\mathbb R^3$, velocity $v\in\mathbb R^3$, and time $t\in[0,\infty)$. The collision operator $Q$ models the effect of collisions between the neutral particles and the background plasma, which can be very complex. We will consider a simplified linear BGK model \cite{bhatnagar1954model} for the collision operator:
\begin{equation}\label{eq:bgk}
    Q\left(f(x,v,t)\right) = \lambda(x) \left[ \mathcal{M}(x, v)\rho(x,t) - f(x,v,t) \right],
\end{equation}
where $\lambda(x) \in \mathbb R_+$ is the rate at which collisions occur, $\mathcal{M}(x, v)$ is the local Maxwellian distribution, i.e., a normal distribution of $v$ with mean $\mu(x) \in \mathbb R^3$ and variance $\sigma^2(x) I$, and $\rho(x,t)\coloneqq \int f(x,v,t) \, \mathrm dv$ is the particle density. In algorithms and implementations, our paper will discretize $(\lambda, \mu, \sigma)$ into a number of cells, in each of which they are assumed constant.

Even this simplified model can be challenging to simulate using traditional deterministic methods due to the high dimensionality of the phase space. Monte Carlo methods are often preferred for such problems, as they can handle high-dimensional spaces more efficiently. However, Monte Carlo methods suffer from high computational costs in regions where the collision rate $\lambda(x)$ is high. Luckily, in that regime the system can often be approximated by a fluid equation, which tracks lower-dimensional moments of $f(x,v,t)$ and is therefore cheaper to simulate. Several hybrid methods have been proposed to combine the accuracy of the kinetic model with the efficiency of the fluid approximation, including domain decomposition methods \cite{blommaert2019spatially}, delta-f methods \cite{brunner1999collisional}, and asymptotic-preserving (AP) methods \cite{jin1999efficient}.

A specific class of asymptotic-preserving methods are asymptotic-preserving Monte Carlo (APMC) methods \cite{dimarco2018asymptotic,mortier2020kinetic}. In these algorithms, the particle dynamics are approximated in such a way that they converge to the fluid limit as the collision rate increases, while still accurately capturing the kinetic behavior when the collision rate is low. The most challenging cases for these methods are the intermediate regimes, where the collision rate is not low enough to be close to the kinetic limit and also not high enough to be close to the fluid limit.

In this paper, we propose an alternative APMC method. Rather than relying on the fluid limit, we rely on a direct approximation of the particle dynamics. The resulting scheme is significantly more accurate. We will also show that, similarly to other APMC methods \cite{mortier2022multilevel}, this method can be incorporated into a multilevel Monte Carlo (MLMC) scheme \cite{giles2008multilevel}. Our MLMC method produces results consistent with fully kinetic simulations, often at a fraction of the computational cost.

The paper is organized as follows. In section~\ref{sec:prelim}, we introduce a standard Monte Carlo scheme and also introduce kinetic-diffusion Monte Carlo (KDMC) \cite{mortier2020kinetic}, which is a state-of-the-art APMC method. In section~\ref{sec:arc-derivation} we derive our new scheme, ARC-MC, and in section~\ref{sec:asymptotic_preserving} we show that it is asymptotic-preserving. In section~\ref{sec:mlmc} we incorporate our scheme into an MLMC framework, named ARC-MLMC. Finally, we perform numerical experiments on ARC-MC and ARC-MLMC in section~\ref{sec:experiments}.

\section{Preliminaries} \label{sec:prelim}
In this section, we introduce some preliminaries on kinetic transport in subsection~\ref{subsec:kinetic}. We then introduce the fluid limit in subsection~\ref{subsec:fluid_limit} and the KDMC method in subsection~\ref{subsec:kdmc}. We emphasize that these introductions are not rigorous, but rather meant to provide intuition of these methods and to highlight the differences with our new method.

\subsection{Fully kinetic simulation} \label{subsec:kinetic}

Equation \eqref{eq:boltzmann} models the particle distribution, but we can also describe the dynamics of the individual particles. This then includes a stochastic component. We can model the position $X(t)$ and velocity $V(t)$ of a single particle with the following set of equations:
\begin{equation}\label{eq:velocity_jump}
    \left\{
    \begin{aligned}
        &\frac{\mathrm dX(t)}{\mathrm dt} = V(t),\\
        &V(t) = V_n, \quad t \in [t_n, t_{n+1}),\\
        &\int_{t_n}^{t_{n+1}} \lambda(X(t))\,\mathrm dt = u_n, \quad u_n \sim \mathrm{Exp}(1),\\
        &V_{n} \sim \mathcal{N}(\mu(X(t_n)), \sigma^2(X(t_n))I),
    \end{aligned}
    \right.
\end{equation}
with initial condition $(X(0), V(0))$ sampled with known density $f(x,v,0)$ and with $t_0 = 0$. The particle undergoes collisions at times $t_n$ for $n \ge 1$. We also introduce the notation $\tau_n = t_{n+1} - t_n$ for the time intervals between collisions.

In the remainder of this paper, we will assume that $V(0) \sim \mathcal{N}(\mu(X(0)), \sigma^2(X(0))I)$. This is not a severe restriction, as we can always simulate the first collision separately if needed and this assumption is valid after the first collision. For those who prefer pseudocode over equations, Algorithm~\ref{alg:velocity_jump_exact} shows how to simulate equations \eqref{eq:velocity_jump} for a particle undergoing $N$ collisions.

\begin{algorithm}[htb!]
    \caption{MC: Simulation of particle for $N$ collisions.}
    \label{alg:velocity_jump_exact}
    \begin{algorithmic}
        \State $x \sim \text{Initial distribution}$
        \State $n \gets 0$
        \While{$n < N$}
            \State $u \sim \mathrm{Exp}(1)$
            \State $v \gets \mu(x) + \sigma(x) \xi$, where $\xi \sim \mathcal{N}(0, I)$
            \While{$u > 0$}
                \State $t_b \gets \text{Time until particle changes cell at current velocity } v$
                \State $\tau \gets \frac{u}{\lambda(x)}$
                \If{$\tau < t_b$} \Comment{Execute velocity change}
                    \State $u \gets 0$
                    \State $x \gets x + v \tau$
                    \State $n \gets n + 1$
                \Else \Comment{Particle changes cell before velocity change, continue}
                    \State $u \gets u - \lambda(x) t_b$
                    \State $x \gets x + v t_b$
                \EndIf
            \EndWhile
        \EndWhile
    \end{algorithmic}
\end{algorithm}

\subsection{The fluid limit} \label{subsec:fluid_limit}

When the collision rate $\lambda$ is high, the particle dynamics can be approximated by a fluid equation. Depending on the parameters $\lambda$, $\mu$, and $\sigma$, the dynamics of the particle can converge to different limits as the collisionality increases, so we must be more specific. Let us introduce rescaled parameters $\widehat{\lambda}$ and $\widehat{\sigma}$ as
\begin{equation}
    \widehat{\lambda}(x) = \frac{\lambda(x)}{\epsilon^2}, \qquad \text{and} \qquad \widehat{\sigma}(x) = \frac{\sigma(x)}{\epsilon},
\end{equation}where $\epsilon>0$ is a small parameter that controls the collisionality of the system.

If we replace $\lambda$ and $\sigma$ by $\widehat{\lambda}$ and $\widehat{\sigma}$ in \eqref{eq:boltzmann}--\eqref{eq:bgk}, and we consider the limit $\epsilon \to 0$, the dynamics of the particle converge to a diffusion process. More precisely, equation \eqref{eq:boltzmann} converges to the diffusion equation \cite{mortier2020kinetic}
\begin{equation}\label{eq:diffusion_limit_pde}
    \partial_t \rho(x, t) = -\nabla \cdot (\mu(x) \rho(x, t)) + \nabla \cdot \left(\frac{1}{\lambda(x)} \nabla(\sigma^2(x) \rho(x, t))\right).
\end{equation}
Notice how the rescaled parameters $\widehat{\lambda}$ and $\widehat{\sigma}$ have been replaced by the original parameters $\lambda$ and $\sigma$ in the limit equation. This is because the $\epsilon$ factors cancel out in the limit. Equation \eqref{eq:diffusion_limit_pde} is the Fokker--Planck equation of the SDE

\begin{equation}\label{eq:diffusion_limit_sde}
    \mathrm dX_t = \left(\mu(X_t) - \frac{\sigma^2(X_t) }{\lambda^2(X_t)} \nabla \lambda(X_t)\right)\,\mathrm dt + \sqrt{\frac{2\sigma^2(X_t)}{\lambda(X_t)}}\,\mathrm dW_t.
\end{equation}

\subsection{Kinetic-diffusion Monte Carlo} \label{subsec:kdmc}

Kinetic-diffusion Monte Carlo (KDMC) \cite{mortier2020kinetic} is a hybrid fluid-kinetic Monte Carlo method that can approximate the dynamics of \eqref{eq:velocity_jump} at a reduced computational cost by switching between fully kinetic motion according to \eqref{eq:velocity_jump} and diffusive motion according to a modified version of \eqref{eq:diffusion_limit_sde}. For the full derivation of KDMC, we refer to \cite{mortier2020kinetic}, but we will give an intuitive overview of the core idea behind KDMC here.

KDMC discretizes the motion of the particle into timesteps of size $\Delta t$. At the beginning of each timestep, the particle is simulated according to \eqref{eq:velocity_jump} until the first collision occurs---let us call that collision time $t + \tau_0$. For the rest of the timestep, i.e., for a time $\theta = \Delta t - \tau_0$, the motion of the particle is approximated as
\begin{equation}\label{eq:kdmc_fluid_sum}
    \mathrm dX_t = A\,\mathrm dt + \sqrt{2D}\,\mathrm dW_t,
\end{equation}
where $A$ and $D$ are chosen so that the mean and variance of the particle's position at time $t + \Delta t$ are the same as those of the true dynamics according to \eqref{eq:velocity_jump}. We refer to \cite{mortier2020kinetic} for the full definitions of $A$ and $D$. It is interesting to note that in the diffusive limit, those $A$ and $D$ converge to the parameters in \eqref{eq:diffusion_limit_sde}. Equation \eqref{eq:kdmc_fluid_sum} is discretized with an Euler--Maruyama scheme, resulting in Algorithm~\ref{alg:kdmc}, which implements KDMC.

It is interesting to study how KDMC behaves as a function of the collisionality. If the collisionality is low, then $\tau_0$ will likely take up most, if not all, of the timestep. In that case, the dynamics of the particle will be dominated by the exact kinetic process and the bias will be small. If the collisionality is high, then $\tau_0$ will likely be small and the dynamics of the particle will be dominated by the fluid approximation. However, despite being dominated by an approximation, the bias will still be small, because the fluid approximation is accurate in the high-collisionality regime. The most challenging regime for KDMC is the intermediate regime, where $\theta$ represents a significant portion of the timestep, but the collisionality is not high enough for the fluid approximation to be accurate. In that regime, the bias of KDMC can be significant.

\begin{algorithm}[htb!]
    \caption{KDMC: Simulation of particle until time $t_\text{end}$.}
    \label{alg:kdmc}
    \begin{algorithmic}
        \State $x \sim \text{Initial distribution}$
        \State $t \gets 0$
        \State $v \gets \mu(x) + \sigma(x) \xi$, where $\xi \sim \mathcal{N}(0, I)$
        \While{$t < t_\text{end}$}
            \State $u \sim \mathrm{Exp}(1)$
            \While{$u > 0$}
                \State $t_b \gets \text{Time until particle changes cell at current velocity}$
                \State $\tau \gets \frac{u}{\lambda(x)}$
                \If{$t + \tau \ge t_\text{end}$ and $t + t_b \ge t_\text{end}$} \Comment{Final time is reached}
                    \State $x \gets x + v (t_\text{end} - t)$
                    \State $t \gets t_\text{end}$
                    \State $u \gets 0$
                \ElsIf{$\tau < t_b$} \Comment{Execute velocity change}
                    \State $x \gets x + v \tau$
                    \State $v \gets \mu(x) + \sigma(x) \xi$, where $\xi \sim \mathcal{N}(0, I)$
                    \State $u \gets 0$
                    \State $t \gets t + \tau$
                \Else \Comment{Particle changes cell before velocity change, continue}
                    \State $u \gets u - \lambda(x) t_b$
                    \State $x \gets x + v t_b$
                    \State $t \gets t + t_b$
                \EndIf
            \EndWhile
            \State $\theta \gets \min\left(\lceil\frac{t}{\Delta t}\rceil\Delta t, t_\text{end}\right) - t$ \Comment{Simulate fluid approximation until next multiple of $\Delta t$}
            \State{Sample $\xi \sim \mathcal{N}(0, I)$}
            \State $x \gets x + A\theta + \sqrt{2D\theta}\xi$\Comment{See \cite{mortier2020kinetic} for the definitions of $A$ and $D$}
            \State $t \gets t + \theta$
        \EndWhile
    \end{algorithmic}
\end{algorithm}

\section{Derivation of ARC-MC}\label{sec:arc-derivation}

In this section, we will derive our asymptotic-preserving Monte Carlo scheme. In contrast to KDMC, our method does not rely on the fluid limit, but rather on a direct approximation of the particle dynamics. Conceptually, we want to replace simulations of particles with high collisionality by simulations of artificial particles with lower collisionality. We do this by modifying the dynamics of the artificial particle such that its final position closely approximates that of the original particle. This way, we can reduce the computational cost of simulating high-collisionality particles with only a minor bias. Based on this central idea, we will call our new method Artificially Reduced Collisionality Monte Carlo (ARC-MC).

\subsection{ARC-MC for spatially homogeneous backgrounds}\label{subsec:homogeneous}
We first consider the case where the parameters $\lambda$, $\mu$, and $\sigma$ of \eqref{eq:boltzmann}--\eqref{eq:bgk} are not spatially dependent. This means that the collision rate $\lambda$ is constant, and that the new velocity after each collision is drawn from a normal distribution with constant mean $\mu$ and standard deviation $\sigma$. In subsection~\ref{subsec:spatially_dependent} we will discuss the more complex case of spatially varying parameters.

\paragraph{The core idea.} We aim to draw Monte Carlo samples from the density $f_N(x, v)$ of the particle position and velocity $(x, v)$ right after a given number $N$ of collisions. Let $p_N(x)$ be the marginal density of the particle's position after $N$ collisions. Because, in our model, the post-collisional velocity depends only on where the collision occurs, $f_N$ factorizes as
\begin{equation}
    f_N(x,v) = p_N(x)\,\mathcal{M}(x,v).
\end{equation}
This means that it suffices to sample from $p_N(x)$ to characterize the full distribution of the particle, drastically reducing the dimensionality of the problem\footnote{Note that this only holds because we condition on the collision index. At a given simulation time, the distribution of the particle's velocity conditioned on its position is not the simple Maxwellian $\mathcal M(x, v)$.}. We will advance $M$ collisions at a time. Given a sample $X_n$ from $p_n$, we can generate a sample $X_{n+M}$ from $p_{n+M}$ by simulating the process exactly:
\begin{equation}\label{eq:exact_position}
    X_{n+M} = X_n + \sum_{i=1}^M V_i \tau_i,
\end{equation}
where the random variables $V_i \sim \mathcal{N}(\mu, \sigma^2I)$ and $\tau_i \sim \mathrm{Exp}(\lambda)$ are drawn independently. Here and hereafter, we suppress the dependence of variables such as $V_i$ and $\tau_i$ on $n$ in notation. We want to avoid drawing $3M$ normal and $M$ exponential samples to combine them in the sum~\eqref{eq:exact_position}. When $M$ is large, doing so would be computationally expensive.

To avoid these expensive samples, we will now approximate the distribution of $X_{n+M}$. We could argue that under the central limit theorem the distribution of $X_{n+M}$ converges to a normal distribution as $M$ increases. However, that approximation is only accurate for large $M$. Instead, we will consider the conditional distribution $\mathbb P(X_{n+M} = x \mid \{\tau_i\}_{i=1}^M)$, where the collision times $\tau_i$ are known. Equation \eqref{eq:exact_position} then becomes a weighted sum of normal random variables, which is again normally distributed. Because the conditional distribution is exactly normal, there is no approximation error when we treat it as such, even for small $M$. In mathematical terms,
\begin{equation}
    V_i \sim \mathcal{N}(\mu, \sigma^2I) \implies V_i \tau_i \mid \tau_i \sim \mathcal{N}(\tau_i\mu, \tau_i^2\sigma^2 I)
\end{equation}
and, thus,
\begin{equation} \label{eq:sumdist}
    \sum_{i=1}^M V_i \tau_i \mid \{\tau_i\}_{i=1}^M\quad\sim\quad\mathcal{N}\Bigl(\mu \sum_{i=1}^M \tau_i, \sigma^2 I \sum_{i=1}^M \tau_i^2 \Bigr).
\end{equation}
Notice how we never actually need to know the individual $\{\tau_i\}_i$, but only their sum and the sum of their squares. If we can efficiently sample from the joint distribution of the sum and the sum of the squares, we can efficiently sample from $p_{n+M}$.

\paragraph{Approximating the distributions of the sums.} The sum of the $\tau_i$ is known to be gamma distributed with shape parameter $M$ and rate parameter $\lambda$:
\begin{equation}\label{eq:sum_tau}
    \sum_{i=1}^M \tau_i \sim \Gamma(M, \lambda).
\end{equation}
As they will be useful when dealing with non-constant parameters in subsection~\ref{subsec:spatially_dependent}, we define rescaled random variables
\begin{equation}
    S = \sum_{i=1}^M \lambda\tau_i
\end{equation}
and
\begin{equation}
    W = \sum_{i=1}^M \biggl(\frac{\lambda\tau_i'}{\sum_{j=1}^M \lambda\tau_j'}\biggr)^2 \qquad \text{with} \qquad \text{$\tau_i' \sim \mathrm{Exp}(\lambda)$ i.i.d.}
\end{equation}
By its construction, $W$ is independent of $S$. Less obviously, the random vector $(\lambda\tau_i/S)_{i=1}^M$, too, is independent of $S$~\cite[Theorem 4.1]{Devroye1986} and is identically distributed to the vector used to define $W$. Hence, the pair $\bigl(\frac{S}{\lambda},\;\frac{S^2W}{\lambda^2}\bigr)$ follows the same joint distribution as $\bigl(\sum_{i=1}^M \tau_i,\;\sum_{i=1}^M \tau_i^2\bigr)$ and sampling from $(S, W)$ gives us $X_{n+M}$ in \eqref{eq:exact_position} by using \eqref{eq:sumdist}.

Sampling $S$ is straightforward using \eqref{eq:sum_tau}:
\begin{equation} \label{eq:S}
    S \sim \Gamma(M, 1).
\end{equation}

Sampling $W$ appears to be more difficult. We cannot directly make use of its formulation as a sum of $M$ terms, since we do not want the cost of sampling $W$ to depend on $M$, and we are not aware of a representation that allows exact sampling at an $M$-independent cost. 

Instead, we will approximate $W$ based on its mean and variance. To calculate those moments of $W$, we use the fact that each $\lambda \tau_i'$ is exponentially distributed with rate 1. Then, by \cite[Theorem 4.1]{Devroye1986},
\begin{equation}
    (Z_1, \ldots, Z_M) \quad\coloneqq\quad  \frac{\left(\lambda \tau_1', \ldots, \lambda \tau_M'\right)}{\sum_{j=1}^M \lambda \tau_j'} \quad\sim\quad \mathrm{Dirichlet}(1, \ldots, 1).
\end{equation}
By exchangeability,
\begin{equation}
    \E[W] = \E\Biggl[\sum_{i=1}^M Z_i^2\Biggr] = M \E[Z_i^2]
\end{equation}
and
\begin{equation}
\begin{aligned}
    \Var[W] &= \E[W^2] - (\E[W])^2 = \E\Biggl[\sum_{i=1}^M Z_i^4\Biggr] + \E\Biggl[\sum_{i \neq j} Z_i^2 Z_j^2\Biggr] - (\E[W])^2\\
    &= M \E[Z_i^4] + M(M-1) \E[Z_i^2 Z_j^2] - (\E[W])^2.
\end{aligned}
\end{equation}
The marginal of $Z_i$ is known to follow a $\mathrm{Beta}(1, M-1)$ distribution. From \cite{DelloSchiavo2019CharacteristicFO} we get
\begin{equation}
    \E[Z_i^2] = \frac{2}{M(M+1)} \qquad \text{and} \qquad \E[Z_i^4] = \frac{24}{M(M+1)(M+2)(M+3)}
\end{equation}
and the cross term
\begin{equation}
    \E[Z_i^2 Z_j^2] = \frac{\Gamma(M)}{\Gamma(M+4)} \left(\frac{\Gamma(3)}{\Gamma(1)}\right)^2 = \frac{4}{M(M+1)(M+2)(M+3)}.
\end{equation}
Combining these results, we obtain
\begin{equation} \label{eq:W_moments}
    \E[W] = \frac2{M+1} \qquad \text{and} \qquad \Var[W] = \frac{4(M-1)}{(M+1)^2(M+2)(M+3)}.
\end{equation}
We note that $W$ is essentially \emph{Greenwood's statistic}, with~\eqref{eq:W_moments} as a known result~\cite{greenwood,moran}.

Motivated by the central limit theorem, one idea is to approximate $W \approx \widetilde W^\mathrm{Normal} \sim \mathcal N(\E[W], \Var[W])$. However, the distribution of $W$ is skewed (and, notably, $W \ge \frac1M$) while the normal distribution is symmetric. This is important for two reasons. First, the sampled $\widetilde W$ is used in Equation~\eqref{eq:sumdist} and if $\widetilde W$ is negative, the variance of the normal distribution in \eqref{eq:sumdist} becomes negative, which is not meaningful. Second, even if we ignore the issue of negative variance, the skewness of $W$ is an important feature of its distribution and taking it into account may lead to a more accurate approximation of $W$ and, thus, of $X_{n+M}$.

To take skewness into account, we have opted to approximate $W - \frac{1}{M}$ by a gamma distribution. We choose the parameters of this gamma distribution so that the mean and variance of $W - \frac{1}{M}$ are matched. For a gamma distribution with shape parameter $\alpha$ and rate parameter $\beta$, the mean is given by $\frac{\alpha}{\beta}$ and the variance by $\frac{\alpha}{\beta^2}$. To match the mean and variance of $W - \frac{1}{M}$, we set
\begin{subequations}
\begin{align}
    \alpha &= \frac{(\E[W] - \frac{1}{M})^2}{\Var[W]} = \frac{(M-1)(M+2)(M+3)}{4M^2},\\
    \beta &= \frac{\E[W] - \frac{1}{M}}{\Var[W]} = \frac{(M+1)(M+2)(M+3)}{4M}.
\end{align}
\end{subequations}
With some abuse of notation, this leads to the approximation
\begin{equation} \label{eq:Vtilde-gamma}
    W\approx \widetilde W \coloneqq  \widetilde W^\mathrm{Gamma} \sim \frac{1}{M} + \Gamma(\alpha, \beta).
\end{equation}

\begin{figure}
    \centering
        \begin{tikzpicture}
        
\begin{groupplot}[group style={
        {group size=2 by 2, horizontal sep=2cm, vertical sep=2cm}},name=t1, height=0.3\textwidth, width=0.45\textwidth,legend style={
        transpose legend,
        legend columns=0,
        draw=none }]

    \nextgroupplot[title={$M=4$ collisions}, legend to name=grouplegend_w_approximation, xlabel={$x\,/\,\E[W]$}, ylabel={$p$}]

            \addplot[black, thin, mark=none] table [x=x, y =true_4, col sep=comma] {data/output_v_given_s.csv};
            \addlegendentry{$W\;\;$}
            \addplot[ferngreen, thick, mark=none, dashed] table [x=x, y =normal_4, col sep=comma] {data/output_v_given_s.csv};
            \addlegendentry{$\widetilde W^\mathrm{Normal}\;\;$}
            \addplot[winered, thick, mark=none, dashdotted] table [x=x, y =gamma_4, col sep=comma] {data/output_v_given_s.csv};
            \addlegendentry{$\widetilde W^\mathrm{Gamma}$}

    \nextgroupplot[title={$M=16$ collisions}, xlabel={$x\,/\,\E[W]$}, ylabel={$p$}]

            \addplot[black, thin, mark=none] table [x=x, y =true_16, col sep=comma] {data/output_v_given_s.csv};
            \addplot[ferngreen, thick, mark=none, dashed] table [x=x, y =normal_16, col sep=comma] {data/output_v_given_s.csv};
            \addplot[winered, thick, mark=none, dashdotted] table [x=x, y =gamma_16, col sep=comma] {data/output_v_given_s.csv};

    \nextgroupplot[title={$M=64$ collisions}, xlabel={$x\,/\,\E[W]$}, ylabel={$p$}]

            \addplot[black, thin, mark=none] table [x=x, y =true_64, col sep=comma] {data/output_v_given_s.csv};
            \addplot[ferngreen, thick, mark=none, dashed] table [x=x, y =normal_64, col sep=comma] {data/output_v_given_s.csv};
            \addplot[winered, thick, mark=none, dashdotted] table [x=x, y =gamma_64, col sep=comma] {data/output_v_given_s.csv};

    \nextgroupplot[title=Approximation error, xlabel={$M$}, ylabel={$W_1(p, p_W)\,/\,\E[W]$}, xmode=log, ymode=log, grid=major, ymin=1e-3, ymax=1e-1]

            \addplot[ferngreen, thick, mark=none, dashed] table [x=n_collisions, y =w_normal, col sep=comma] {data/output2_v_given_s.csv};
            \addplot[winered, thick, mark=none, dashdotted] table [x=n_collisions, y =w_gamma, col sep=comma] {data/output2_v_given_s.csv};

            % \addplot[orientblue, thick, dotted, domain=2:256] {200*x^(-1)};
            % \addlegendentry{$O(N^{-1})$}

\end{groupplot}

    \node at (6.5,0)
    [below, yshift=-16\pgfkeysvalueof{/pgfplots/every axis title shift}]
    {\ref{grouplegend_w_approximation}};

\end{tikzpicture}
    \caption{Comparison of the distribution of $W$ to the proposed normal and gamma approximations for different numbers of collisions. We denote the PDF of a random variable $Y$ by $p_Y$. The bottom right subplot shows the 1-Wasserstein distance between $p_W$ and its approximations.}
    \label{fig:approximation_w}
\end{figure}
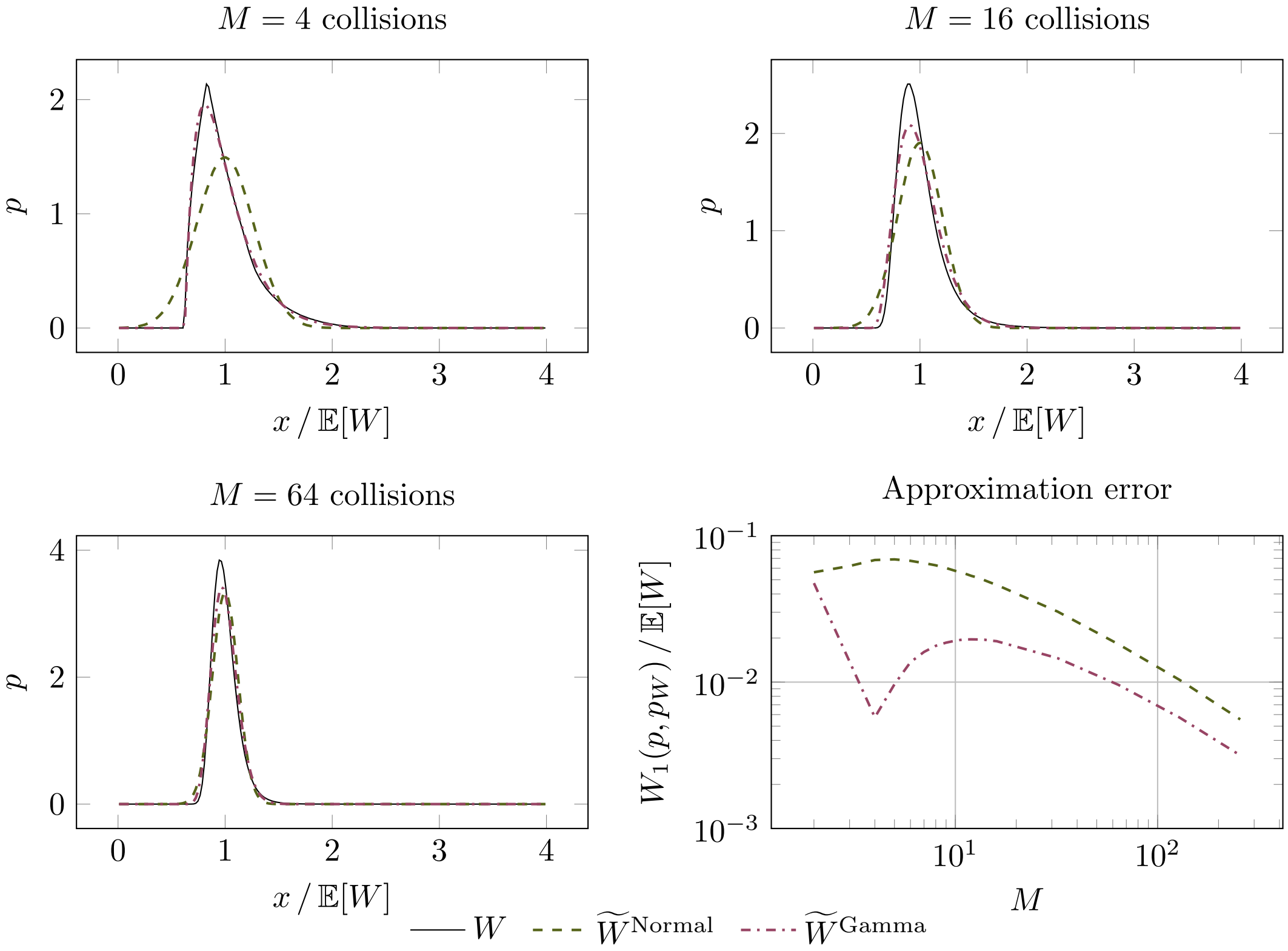

To analyze the accuracy of both approximations to $W$, we sampled $W$, $\widetilde W^\mathrm{Normal}$, and $\widetilde W = \widetilde W^\mathrm{Gamma}$ with $10^6$ samples each and compared the empirical distributions in Figure~\ref{fig:approximation_w}, rescaling by $\E[W]$ to compare $W$ at the same scale for all $M$. The bottom right subplot shows the 1-Wasserstein distance between the true distribution and the approximations as a function of the number of collisions. It is clear that the gamma approximation is significantly more accurate than the normal approximation. It captures the fact that the true distribution is skewed, which the normal approximation cannot.

Based on these results, we select the gamma approximation $\widetilde W = \widetilde W^\mathrm{Gamma}$ for ARC-MC.

\begin{remark} \label{rem:smallMexact}
    We note that for $M \le 4$, it is cheaper to sample \eqref{eq:exact_position} exactly by summing $M$ terms than to sample from $S$ and our gamma approximation $\widetilde W$. Since that approximation is also at its least accurate for small $M$, we advise to use exact sampling for $M \le 4$.
\end{remark}

\paragraph{The full scheme.} Putting it all together, we can now approximate the position after $M$ collisions as
\begin{equation}\label{eq:position_approximation}
    X_{n+M} \approx X_n + \mu \frac{S}{\lambda} + \sigma \sqrt{\frac{S^2\widetilde W}{\lambda^2}} \xi,
\end{equation}
where $S$ and $\widetilde W$ follow \eqref{eq:S} and \eqref{eq:Vtilde-gamma}, respectively, and where $\xi \sim \mathcal{N}(0, I)$.

\subsection{ARC-MC for general backgrounds}\label{subsec:spatially_dependent}

In any realistic application, the parameters $\lambda$, $\mu$, and $\sigma$ depend on the position of the particle. This means that we can no longer assume that the $\tau_i$ are identically distributed, which makes a derivation like the one above impossible. While the scheme we will propose for this setting is not exact, we will ensure that it converges to the exact scheme for $M = 1$. In some sense, we will pretend that the particle moves from $X_{n}$ to $X_{n+M}$ in a straight line, replacing the $M$ collisions by a single effective collision.

In an exact scheme, where we simulate every collision, we would find the $\tau$ that solves the integral equation
\begin{equation}
    \int_{t_n}^{t_n+\tau} \lambda(X(t))\,\mathrm dt = u
\end{equation}
with $u \sim \mathrm{Exp}(1)$ and $X(t) = X(t_n) + v_n (t - t_n)$, where $v_n\sim \mathcal N(\mu(X(t_n)), \sigma^2(X(t_n))\,I)$, as seen in \eqref{eq:velocity_jump}. We would then update the particle position to
\begin{equation}\label{eq:heterogeneous_exact}
    X_{n+1} = X_n + v_n \tau.
\end{equation}

In the exact scheme, $u$ represents the normalized time until a single collision. For ARC-MC, we replace $u$ by $S$ (distributed as in \eqref{eq:S}), which represents the normalized time until $M$ collisions. This results in the integral equation
\begin{equation}\label{eq:integral_approximation}
    \int_{t_n}^{t_n+\tau} \lambda(\widetilde X(t))\,\mathrm dt = S,
\end{equation}
where $\widetilde X(t) = X(t_n) + v_\mathrm{eff} (t - t_n)$ is the approximated position of the particle, moving with an effective velocity
\begin{equation}
    v_\mathrm{eff} \sim \mathcal N(\mu(X(t_n)), \sigma^2(X(t_n)) \widetilde W\,I),
\end{equation}
where $\widetilde W$ is distributed as in \eqref{eq:Vtilde-gamma}. This velocity is chosen so that if the particle were to move in a straight line with this velocity for time $\tau$, it would approximately reach the same position as if it had undergone $M$ collisions. We then update
\begin{equation}
    X_{n+M} \approx X_n + v_\mathrm{eff} \tau.
\end{equation}

Algorithm~\ref{alg:multi_collision} shows how ARC-MC can be implemented. We invite the reader to compare it to Algorithm~\ref{alg:velocity_jump_exact} to see how we have replaced the simulation of $M$ collisions by a single step with an effective velocity. We also note that if $M = 1$, the scheme reduces to the exact scheme in Algorithm~\ref{alg:velocity_jump_exact}, which means that it gives the exact result.

ARC-MC can now take the heterogeneity of $\lambda$ into account, but not that of $\mu$ and $\sigma$. In section~\ref{sec:experiments}, we will show that the correction we propose in this section significantly reduces the bias in cases where only $\lambda$ is heterogeneous. However, in cases where $\mu$ and $\sigma$ are also heterogeneous, the bias remains significant. We essentially assume that $\mu$ and $\sigma$ are constant within a single step. This is similar to schemes such as Euler--Maruyama, and we postulate that this also results in a weak error of order $\mathcal O(M)$. Experimental results in section~\ref{sec:experiments}, shown in Figure~\ref{fig:approximation_fully_heterogeneous}, support this claim. ARC-MLMC, our multilevel algorithm presented in section~\ref{sec:mlmc}, removes this bias.

\begin{algorithm}[htb!]
    \caption{ARC-MC: Simulation of a particle for $N$ collisions using our proposed approximation scheme. The parameter $M$ determines how many collisions we will combine into a single step.}
    \label{alg:multi_collision}
    \begin{algorithmic}
        \State $x \sim \text{Initial distribution}$
        \State $n \gets 0$
        \While{$n < N$}
            \State $M \gets \min(N - n, M)$
            \If{$M \le 4$} \Comment{For small $M$, sample exactly}
                \State Sample $M$ unscaled collision times $\tau_i \sim \mathrm{Exp}(1)$
                \State $S \gets \sum_{i=1}^M \tau_i$
                \State $\tilde{W} \gets \sum_{i=1}^M (\tau_i/S)^2$
            \Else \Comment{For larger $M$, use the approximation}
                \State $S \sim \Gamma(M, 1)$
                \State $\tilde{W} \sim \left(\frac{1}{M} + \Gamma\left(\frac{(M-1)(M+2)(M+3)}{4M^2}, \frac{(M+1)(M+2)(M+3)}{4M}\right)\right)$
            \EndIf
            \State $\xi \sim \mathcal{N}(0, I)$
            \State $v_\mathrm{eff} \gets \mu(x) + \sigma(x) \sqrt{\tilde{W}}\,\xi$
            \While{$S > 0$}
                \State $t_b \gets \text{Time until particle changes cell at current effective velocity}$
                \State $\tau \gets \frac{S}{\lambda(x)}$
                \If{$\tau < t_b$} \Comment{Execute velocity change}
                    \State $S \gets 0$
                    \State $x \gets x + v_\mathrm{eff} \tau$
                    \State $n \gets n + M$
                \Else \Comment{Particle changes cell before velocity change, continue}
                    \State $S \gets S - \lambda(x) t_b$
                    \State $x \gets x + v_\mathrm{eff} t_b$
                \EndIf
            \EndWhile
        \EndWhile
    \end{algorithmic}
\end{algorithm}

\subsection{Comparison to KDMC}\label{subsec:comparison_kdmc}

We would like to emphasize several differences between our scheme and KDMC. The most important difference is that our scheme samples the conditional distribution \eqref{eq:sumdist} rather than directly sampling the distribution of $X_{n+M}$ or $X(t_n + \Delta t)$. It is this change that allows us to avoid the fluid approximation, which is the main source of bias in KDMC. Instead, with homogeneous backgrounds, the bias in our scheme is due to the approximation of $W$ by $\widetilde W$. As we will see in section~\ref{sec:experiments}, this bias is small, even for small $M$.

Another more subtle difference is in the way the schemes converge to the true dynamics in the kinetic and diffusive limits. As we will show in the next section, if $M$ is adjusted accordingly, ARC-MC converges to the true dynamics in the diffusive limit and the diffusive step of KDMC does as well. However, in the kinetic limit, where it is natural to take $M = 1$, our scheme reproduces the true dynamics, but the diffusive step of KDMC does not. In order to achieve convergence to the true dynamics in the kinetic limit, KDMC needs to switch between the diffusive and kinetic steps. This leads to a third difference between our scheme and KDMC. KDMC always simulates the particle for a fixed timestep $\Delta t$, which indirectly controls how much weight is given to the kinetic and diffusive steps. Since our scheme does not switch between these two types of motion, we can choose to simulate a fixed number of collisions $M$ instead of a fixed timestep. We consider this an advantage, as $M$ is more directly linked to the expected bias and speedup of the scheme and is thus easier to tune.

Finally, we discuss the difference between our scheme and KDMC in terms of how they handle the heterogeneity of the parameters $\lambda$, $\mu$, and $\sigma$. In KDMC, the motion of the particle is approximated by an SDE, which (in high collisionality regimes) is accurate even in general heterogeneous backgrounds. A discretization error shows up because this SDE is then approximately simulated using a modified Euler-Maruyama scheme. Given an SDE
\begin{equation}
    dX_t = a(X_t)\,\mathrm dt + b(X_t) dW_t,
\end{equation}
their modified Euler--Maruyama scheme is given by
\begin{equation}
    X^* = X_n + \frac{1}{2} a(X_n) \Delta t,
\end{equation}
\begin{equation}
    X_{n+1} = X_n + a(X^*) \Delta t + b(X^*) \sqrt{\Delta t} \xi_n.
\end{equation}
This scheme may remind the reader of some type of midpoint method, which are typically of higher order. We note that this is not the case here, as the scheme only takes the deterministic drift into account when calculating $X^*$. To the best of our knowledge, its weak error remains $O(\Delta t)$. ARC-MC takes the heterogeneity of $\lambda$ into account, but not that of $\mu$ and $\sigma$. We have postulated that this also results in a weak error of order 1.

\section{Asymptotic-preserving property}\label{sec:asymptotic_preserving}

We have called ARC-MC an asymptotic-preserving scheme, but have not yet defined this property, nor have we shown that ARC-MC satisfies it. It is known that the true dynamics of the particle converge to a certain limit as the collisionality approaches infinity. Our scheme approximates the true dynamics, so it is natural to ask whether or not it converges to the same limit, or to be more precise, whether or not it converges to a consistent discretization of the same limit. If it does, we say that ARC-MC is asymptotic-preserving. 

In this section, we will show that ARC-MC, if the parameter $M$ is adjusted appropriately, is asymptotic-preserving in the diffusive limit. First, we will show that in the diffusive limit, ARC-MC converges to a certain limit scheme. Then, we will show that this limit scheme is a consistent discretization of Equation~\eqref{eq:diffusion_limit_sde}.

\paragraph{The limit scheme.}

We will introduce another scaled parameter,
\begin{equation}
   \widehat{M} = \left\lfloor\frac{M}{\epsilon^2}\right\rfloor.
\end{equation}
Let us now look at the limit of ARC-MC, using the rescaled parameters $\widehat{\lambda}$, $\widehat{\sigma}$, and $\widehat{M}$, as $\epsilon \to 0$. Using $\widehat{M}$ ensures that as the collisionality increases, we still simulate roughly the same amount of time in each step.

Let us first look at $\widetilde W$. We chose $\widetilde W$ to have the same mean and variance as $W$, so by~\eqref{eq:W_moments}, $\epsilon^{-2}\widetilde W$ has mean $\frac{2\epsilon^{-2}}{\widehat M+1} \to \frac{2}{M}$ and variance $\epsilon^{-4}\,O(\widehat M^{-3}) = O(\epsilon^2) \to 0$. Hence,
\begin{equation}
    \lim_{\epsilon \to 0} \epsilon^{-2}\widetilde W = \frac{2}{M}.
\end{equation}
Similarly, $\epsilon^2 S$ has mean $\epsilon^2 \widehat M \to M$ and variance $\epsilon^4 \widehat M \to 0$, so
\begin{equation}
    \lim_{\epsilon \to 0} \epsilon^2 S = M.
\end{equation}

If we use these limits in the scheme, we find
\begin{equation}
    \lim_{\epsilon \to 0} v_\mathrm{eff} = \mu(X(t)) + \sqrt{\frac{2\sigma^2(X(t))}{M}}\,\xi, \qquad \xi \sim \mathcal N(0, I)
\end{equation}
and
\begin{equation}
    \lim_{\epsilon \to 0} \epsilon^2 \int_{t_n}^{t_n+\tau} \widehat \lambda(X(t))\,\mathrm dt = \int_{0}^{\tau} \lambda(X(t) + v_{\mathrm{eff}}s) ds = M.
\end{equation}

Since $\widehat M \to \infty$, we write $X_n$ as $X(t)$ and $X_{n+\widehat M}$ as $X(t + \tau)$, which results in the following limit scheme:
\begin{enumerate}
    \item Sample $v_{\mathrm{eff}} \sim \mathcal N(\mu(X(t)), \frac{2\sigma^2(X(t))}{M} I)$.
    \item Solve the integral equation $\int_{0}^{\tau} \lambda(X(t) + v_{\mathrm{eff}}s) \mathrm ds = M$ for $\tau$.
    \item Update $X(t + \tau) = X(t) + v_{\mathrm{eff}} \tau$.
\end{enumerate}

We note that, even though the limit scheme is derived from ARC-MC, in which the $M$ parameter is an integer, the limit scheme is well-defined for any positive real $M$. In fact, allowing $M$ to be a positive real number will be necessary for the convergence argument below, as we will need to take the limit $M \to 0$.

\paragraph{Convergence of the limit scheme}
As in section~\ref{sec:prelim}, we will present only a formal argument without making the notion of convergence precise.

Now that we have derived the limit scheme, we still need to show that it is a consistent discretization of equation \eqref{eq:diffusion_limit_sde}. To build some intuition, let us first look at the case of constant parameters. If the parameters $\lambda$, $\mu$, and $\sigma$ do not depend on the position, the integral equation can be solved explicitly and the limit scheme becomes
\begin{equation}
    X(t + \tau) = X(t) + \mu \tau + \sqrt{\frac{2\sigma^2}{\lambda} \tau} \xi,
\end{equation}where $\xi \sim \mathcal N(0, I)$ and $\tau = \frac{M}{\lambda}$. This is an Euler--Maruyama discretization of the SDE \eqref{eq:diffusion_limit_sde} with timestep $\tau$. Hence, in the case of constant parameters ARC-MC is asymptotic-preserving.

Now that we have built some intuition, let us show that the limit scheme is also a consistent discretization of equation \eqref{eq:diffusion_limit_sde} in the case of space-dependent parameters. To do so, we will show that in the limit $M \to 0$, which corresponds to $\tau\to0$, the scheme converges to equation \eqref{eq:diffusion_limit_sde}. For the sake of simplicity, we will limit ourselves to the one-dimensional case for this analysis, but the results can be generalized to higher dimensions. We will start by deriving expansions of the relevant quantities valid for small $M$. A small $M$ also implies small $\tau$, and for small $\tau$, $X(t + \tau)$ should be close to $X(t)$, so we can use a Taylor expansion of $\lambda$ around $X(t)$:
\begin{equation}
    \lambda(X(t) + \delta) = \lambda(X(t)) + \partial_x \lambda(X(t)) \delta + O(\delta^2),
\end{equation}
where $\delta$ is a small perturbation. Plugging this into the integral equation, we find
\begin{equation}
    \int_{0}^{\tau} \lambda(X(t) + v_{\mathrm{eff}}s) \mathrm ds = \int_{0}^{\tau} \lambda(X(t)) + \partial_x \lambda(X(t)) v_{\mathrm{eff}}s + O((v_{\mathrm{eff}}s)^2) \mathrm ds.
\end{equation}
So we can find $\tau$ as the solution of:
\begin{equation}\label{eq:tau_implicit}
    \lambda(X(t)) \tau + \frac{1}{2} \partial_x \lambda(X(t)) v_{\mathrm{eff}} \tau^2 = M + O(M^2).
\end{equation}
We can express $\tau$ as
\begin{equation}
    \tau = \frac{M}{\lambda(X(t))} + O(M\sqrt{M}).
\end{equation}
Plugging this into the second term of equation \eqref{eq:tau_implicit}, we find\footnote{The presence of $M^2$ in the second term may seem to conflict with the $\mathcal O(M^2)$ term, but remember that $v_{\mathrm{eff}}$ is of order $\frac{1}{\sqrt{M}}$, so the second term is actually of order $M^{1.5}$.}
\begin{equation}
    \tau = \frac{M}{\lambda(X(t))} - \frac{M^2 \partial_x \lambda(X(t)) v_{\mathrm{eff}}}{2\lambda^3(X(t))} + O(M^{2}).
\end{equation}

So now $X(t + \tau)$ can be expressed as
\begin{equation}
    X(t + \tau) = X(t) + v_{\mathrm{eff}} \tau = X(t) + \frac{M}{\lambda(X(t))} v_{\mathrm{eff}} - \frac{M^2 \partial_x \lambda(X(t)) v_{\mathrm{eff}}^2}{2\lambda^3(X(t))} + O(M^{1.5}).
\end{equation}

Now consider the first two moments of $X(t + \tau)$. The mean is given by
\begin{equation}
    \E[X(t + \tau)] = X(t) + \frac{M}{\lambda(X(t))} \mu(X(t)) - \frac{M^2 \partial_x \lambda(X(t)) (2\frac{\sigma^2(X(t))}{M} + \mu^2(X(t)))}{2\lambda^3(X(t))} + O(M^{1.5}),
\end{equation}
where we have used that
\begin{equation}
    \E[v_{\mathrm{eff}}^2] = (\E[v_{\mathrm{eff}}])^2 + \Var[v_{\mathrm{eff}}] = \mu^2(X(t)) + 2\frac{\sigma^2(X(t))}{M}.
\end{equation}
The variance is given by
\begin{equation}
    \Var[X(t + \tau)] = \frac{M^2}{\lambda^2(X(t))} \Var[v_{\mathrm{eff}}] + O(M^2) = 2\frac{\sigma^2(X(t))}{\lambda^2(X(t))} M + O(M^{2}).
\end{equation}

If we normalize by $M/\lambda(X(t))$, the leading-order term of the random timestep $\tau$, we find
\begin{equation}
    \lim_{M \to 0} \frac{\E[X(t + \tau)] - X(t)}{M/\lambda(X(t))} = \mu(X(t)) - \frac{\sigma^2(X(t))\, \partial_x \lambda(X(t))}{\lambda^2(X(t))},
\end{equation}
and
\begin{equation}
    \lim_{M \to 0} \frac{\Var[X(t + \tau)]}{M/\lambda(X(t))} = 2\frac{\sigma^2(X(t))}{\lambda(X(t))}.
\end{equation}
These limits are the drift and diffusion coefficients of~\eqref{eq:diffusion_limit_sde}---which matches the true dynamics---and so the limit scheme is a consistent discretization. Hence, we can conclude that ARC-MC is asymptotic-preserving.

\section{Multilevel Monte Carlo}\label{sec:mlmc}

Multilevel Monte Carlo (MLMC) \cite{giles2008multilevel} is a variance reduction technique whose impact on Monte Carlo methods has been significant; see~\cite{giles2015multilevel} for an overview. The core idea is to use a hierarchy of approximations with different levels of accuracy and computational cost. The coarsest levels are the least accurate, but are also typically orders of magnitude cheaper to compute. The finest level is the most accurate, but also the most expensive. By combining samples from all levels in a clever way, we can obtain an estimate that is as accurate as the finest level, but at a fraction of the cost.

In our case, we can use Algorithm~\ref{alg:multi_collision} with different values of $M$ to create a hierarchy of approximations. We will use $L+1$ levels, with a lowercase $\ell$ in the superscript of the variables to denote the level. The coarsest level will be $\ell = 0$, and the finest level will be $\ell = L$. The value of $M$ at level $\ell$ will be denoted by $M_\ell$ and we assume that $M_{\ell-1} = a_\ell M_\ell$ for each $\ell$, with $a_\ell$ an integer greater than 1.

We will describe our multilevel algorithm ARC-MLMC for a scalar quantity of interest, $\E[Q]$, where $Q$ is a function of a particle trajectory. For example, $Q$ could be the final position of the particle after a fixed number of collisions, or the indicator function of whether the particle ends up in a certain bin.

\begin{remark}
    In our experiments in section~\ref{sec:experiments}, we will estimate the density in \emph{each} bin. This corresponds to estimating multiple quantities of interest at once.
\end{remark}

We want to estimate $\E[Q_L]\approx\E[Q]$, the quantity of interest at the finest level considered (i.e., when simulating particles with only $M_L$ collisions combined in each step). Using the typical MLMC telescoping sum, we can write
\begin{equation}\label{eq:mlmc_telescoping}
    \E[Q_L] = \E[Q_0] + \sum_{\ell=1}^{L} \E[Q_\ell - Q_{\ell-1}].
\end{equation}
The key to a performant MLMC simulation algorithm is to estimate the terms $\E[Q_\ell - Q_{\ell-1}]$ efficiently. If we can sample from $Q_\ell$ and $Q_{\ell-1}$ in a correlated way, the sample difference is a low-variance estimator for $\E[Q_\ell - Q_{\ell-1}]$, which means that we can estimate the expectation with only a few samples. This leads to the unbiased estimator
\begin{equation} \label{eq:mlmc_estimator}
    \E[Q_L] \approx \frac{1}{J_0} \sum_{i=1}^{J_0} Q_0^{(i)} + \sum_{\ell=1}^L \frac{1}{J_\ell} \sum_{i=1}^{J_\ell} \left(Q_\ell^{(i)} - \widehat Q_{\ell-1}^{(i)}\right),
\end{equation}
where $Q_\ell^{(i)}$ and $\widehat Q_{\ell-1}^{(i)}$ are correlated samples distributed as $Q_\ell$ and $Q_{\ell-1}$, respectively, and where $J_\ell$ is the number of samples (or correlated sample pairs) taken at level $\ell$. The details of how we generate correlated samples are discussed in subsection~\ref{subsec:correlated_sampling}.

Another important aspect of MLMC is the selection of the levels (i.e., $\{M_\ell\}_\ell$) and the number of samples per level (i.e., $\{J_\ell\}_\ell$). The goal is to minimize the total computational cost while achieving a desired accuracy. In subsection~\ref{subsec:sample_allocation}, we will discuss our approach to sample allocation and cost analysis; finally, in subsection~\ref{subsec:level_selection}, we discuss level selection.

\subsection{Correlated sampling}\label{subsec:correlated_sampling}

To create correlated samples $(Q_\ell, \widehat Q_{\ell-1}) \coloneqq (Q_\ell^{(i)}, \widehat Q_{\ell-1}^{(i)})$ between two levels $\ell$ and $\ell-1$, we reuse the random numbers generated to compute $Q_\ell$ to produce the random numbers used in computing $\widehat Q_{\ell-1}$. As the former uses more random numbers than the latter, this mapping is not straightforward and we need to combine multiple random numbers from level $\ell$ to form the random numbers used in level $\ell-1$. This combination must be done carefully to ensure that the resulting random numbers are still distributed according to the same distribution as in the non-correlated case. Every sample $\widehat S_{\ell-1}$ of $S(M=M_{\ell-1})$ drawn to compute $\widehat Q_{\ell-1}$ must be formed from $a_\ell$ consecutive samples $S_\ell^j$ of $S(M=M_\ell)$ drawn to compute $Q_\ell$. The same holds for $\widetilde W$ and $\xi$.

For $S$, we can simply use the fact that the sum of $a_\ell$ independent gamma distributed random variables with the same rate parameter is again gamma distributed, with the shape parameters added. That is, choosing
\begin{equation}
    \widehat S_{\ell-1} = \sum_{j=1}^{a_\ell} S_\ell^j \sim \Gamma(a_\ell M_\ell, 1) = \Gamma(M_{\ell-1}, 1)
\end{equation}
results in $\widehat S_{\ell-1}$ being distributed as $S(M=M_{\ell-1})$ and gives good correlation between levels.

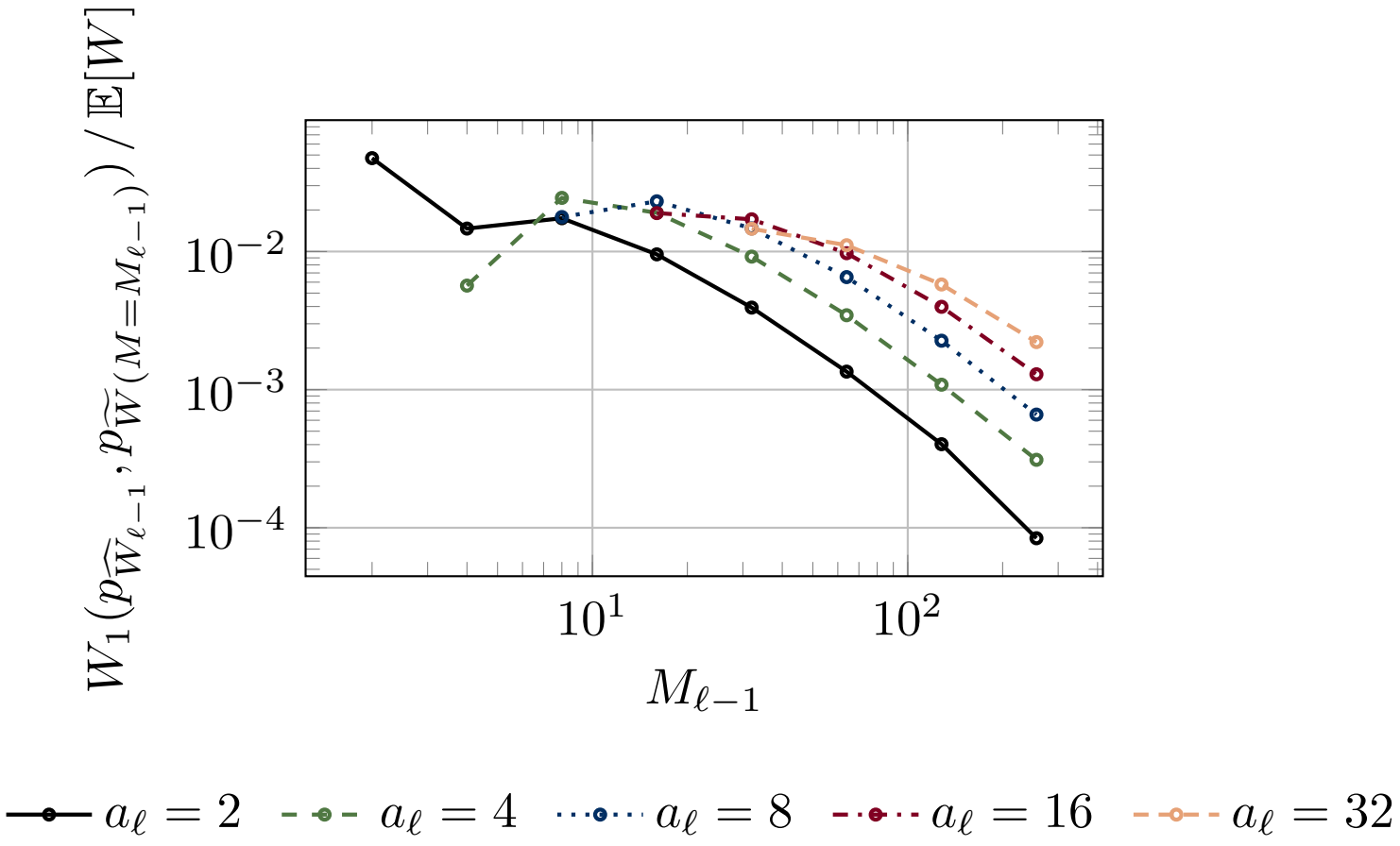
\begin{figure}
    \centering
    \begin{tikzpicture}
    \definecolor{ferngreen}{rgb}{0.31, 0.47, 0.26}
    \definecolor{winered}{rgb}{0.5, 0.0, 0.13}
    \definecolor{orientblue}{rgb}{0.0, 0.18, 0.39}

    % Sort Data
    \pgfplotstablesort[sort key=a,col sep=comma]\sorteddata{data/output_w_multilevel.csv}

    \begin{groupplot}[
        group style={
            group size=1 by 1, 
            horizontal sep=2cm, 
            vertical sep=2cm
        },
        height=0.3\textwidth, 
        width=0.45\textwidth,
        legend style={
            transpose legend,
            legend columns=0,
            draw=none
        }
    ]

    \nextgroupplot[
        name=mainplot,
        xmode=log, 
        ymode=log,
        grid=major,
        xlabel={$M_{\ell-1}$}, 
        ylabel={$W_1(p_{\widehat W_{\ell-1}},p_{\widetilde W(M=M_{\ell-1})})\,/\,\E[W]$},
        legend to name=grouplegend,
        unbounded coords=discard,
        every axis plot/.append style={thick, mark options={solid, scale=0.5}}
    ]
        \addplot[color=black, solid, mark=o] 
            table [x=n_collisions, y=w_diff, col sep=comma, restrict expr to domain={\thisrow{a}}{2:2}] \sorteddata;
        \addlegendentry{$a_\ell=2\;\;$}

        \addplot[color=ferngreen, dashed, mark=o] 
            table [x=n_collisions, y=w_diff, col sep=comma, restrict expr to domain={\thisrow{a}}{4:4}] \sorteddata;
        \addlegendentry{$a_\ell=4\;\;$}

        \addplot[color=orientblue, dotted, mark=o] 
            table [x=n_collisions, y=w_diff, col sep=comma, restrict expr to domain={\thisrow{a}}{8:8}] \sorteddata;
        \addlegendentry{$a_\ell=8\;\;$}
        \addplot[color=winered, dashdotted, mark=o] 
            table [x=n_collisions, y=w_diff, col sep=comma, restrict expr to domain={\thisrow{a}}{16:16}] \sorteddata;
        \addlegendentry{$a_\ell=16\;\;$}

        \addplot[color=apricotorange, densely dashed, mark=o] 
            table [x=n_collisions, y=w_diff, col sep=comma, restrict expr to domain={\thisrow{a}}{32:32}] \sorteddata;
        \addlegendentry{$a_\ell=32$}

    \end{groupplot}

    \node at (mainplot.south)
    [below, yshift=-3\pgfkeysvalueof{/pgfplots/every axis title shift}]
    {\ref{grouplegend}};

\end{tikzpicture}

    \caption{Wasserstein-1 distance between $\widetilde W(M=M{\ell-1})$ and $\widehat W_{\ell-1}$ for different numbers of collisions, based on $10^7$ samples for every data point. We denote the PDF of a random variable $Y$ by $p_Y$.}
    \label{fig:w_multilevel}
\end{figure}

Combining the different $\widetilde W_\ell^j$ into $\widehat W_{\ell-1}$ is more challenging. We are not aware of a way to combine the gamma distributed variables into a single gamma distributed variable with the correct shape and rate parameters while maintaining good correlation. Instead, we note that
\begin{equation}
    W_{\ell-1} \qquad \text{and} \qquad \frac{1}{(\widehat S_{\ell-1})^2 } \sum_{j=1}^{a_\ell} (S_\ell^j)^2 W_\ell^j
\end{equation}
have identical distributions. We use this as motivation to define
\begin{equation} \label{eq:Wl-1-approx}
    \widehat W_{\ell-1} = \frac{1}{(\widehat S_{\ell-1})^2 } \sum_{j=1}^{a_\ell} (S_\ell^j)^2 \widetilde W_\ell^j
\end{equation}
and use this in computing $\widehat Q_{\ell-1}$. However, we note that $\widetilde W$ being only an approximation of $W$ results in $\widehat W_{\ell-1}$ not being exactly distributed as $\widetilde W(M = M_{\ell-1})$. Hence we are no longer estimating the exact difference $\E[Q_\ell - Q_{\ell-1}]$, but rather an approximation of it. The estimator~\eqref{eq:mlmc_estimator} acquires a small bias. However, \begin{itemize}
    \item subsection~\ref{subsec:homogeneous} showed that the gamma approximation for $W$ is very accurate,
    \item Figure~\ref{fig:w_multilevel} shows that the distribution of $\widehat W_{\ell-1}$ is very close to that of $\widetilde W(M=M_{\ell-1})$ for different values of $a_\ell$, and
    \item in all experiments of section~\ref{sec:experiments}, the bias caused by the use of $\widehat W_{\ell-1}$ is below the observed statistical errors.
\end{itemize}
Therefore we believe that this is an acceptable compromise to obtain good correlation between levels.

Finally, we need to combine the different normal random variables $\xi_\ell^j$ into a single normal random variable $\widehat \xi_{\ell-1}$. We propose to use a weighted average:
\begin{equation}
    \widehat \xi_{\ell-1} = \frac{1}{\widehat S_{\ell-1} \sqrt{\widehat W_{\ell-1}}} \sum_{j=1}^{a_\ell} S_\ell^j \sqrt{\widetilde W_\ell^j}\,\xi_\ell^j.
\end{equation}
It can be checked that $\widehat \xi_{\ell-1}$ is again normally distributed with mean 0 and variance 1, despite the inexact nature of $\widehat W_{\ell-1}$.

With the exception of the small bias due to \eqref{eq:Wl-1-approx}, this procedure ensures that the new samples at level $\ell-1$ are still distributed according to the correct distribution. Crucially, to ensure good correlation between the quantities of interest at the two levels, we have constructed the new random variables so that if the parameters $\lambda$, $\mu$, and $\sigma$ are constant, then the new position at level $\ell-1$ is exactly equal to the position at level $\ell$.

\begin{remark}\label{rem:QL=Q}
    It can often be a good idea to choose $M_L = 1$, so that $Q_L = Q$: the finest level corresponds to the exact simulation of all collisions. In that case, the MLMC estimator is unbiased (see \eqref{eq:mlmc_telescoping}) except for the small error introduced in approximating the telescoping sum with \eqref{eq:Wl-1-approx}.
\end{remark}

Pseudocode for the correlated sampling procedure is given in Algorithm~\ref{alg:correlated_arcmc}. This can then be used in the overall MLMC algorithm, given in Algorithm~\ref{alg:arc_mlmc}.

\begin{algorithm}[htb!]
    \caption{Correlated ARC-MC: Correlated simulation of two particles for $N$ collisions using our proposed approximation scheme. The particle $x$ is simulated with parameter $M_\ell$ and the particle $\widehat x$ with parameter $M_{\ell-1} = a_\ell M_\ell$. For the sake of simplicity, we assume that $N$ is a multiple of $M_{\ell-1}$.}
    \label{alg:correlated_arcmc}
    \begin{algorithmic}
        \State $x \sim \text{Initial distribution}$
        \State $\widehat x \gets x$
        \State $n \gets 0$
        \While{$n < N$}
            \For{$j = 1$ to $a_\ell$} \Comment{Simulate $a_\ell$ steps for level $\ell$}
                \State $S^j \sim \Gamma(M_\ell, 1)$ \Comment{Exact sampling should be used for $M_\ell \le 4$}
                \State $W^j \sim \left(\frac{1}{M_\ell} + \Gamma\left(\frac{(M_\ell-1)(M_\ell+2)(M_\ell+3)}{4M_\ell^2}, \frac{(M_\ell+1)(M_\ell+2)(M_\ell+3)}{4M_\ell}\right)\right)$
                \State $\xi^j \sim \mathcal{N}(0, I)$
                \State $v_{\mathrm{eff}} \gets \mu(x) + \sigma(x) \sqrt{W^j}\,\xi^j$
                \State $u \gets S^j$
                \While{$u > 0$}
                    \State $t_b \gets \text{Time until particle $x$ changes cell at current effective velocity}$
                    \State $\tau \gets \frac{u}{\lambda(x)}$
                    \If{$\tau < t_b$}
                        \State $u \gets 0$
                        \State $x \gets x + v_\mathrm{eff} \tau$
                    \Else
                        \State $u \gets u - \lambda(x) t_b$
                        \State $x \gets x + v_\mathrm{eff} t_b$
                    \EndIf
                \EndWhile
            \EndFor
            \State $\widehat S \gets \sum_{j=1}^{a_\ell} S^j$ \Comment{Simulate 1 step for level $\ell-1$}
            \State $\widehat W \gets \frac{1}{\widehat S^2 } \sum_{j=1}^{a_\ell} (S^j)^2 W^j$
            \State $\widehat \xi \gets \frac{1}{\widehat S \sqrt{\widehat W}} \sum_{j=1}^{a_\ell} S^j \sqrt{W^j}\,\xi^j$
            \State $v_\mathrm{eff} \gets \mu(\widehat x) + \sigma(\widehat x) \sqrt{\widehat W}\,\widehat \xi$
            \State $u \gets \widehat S$
            \While{$u > 0$}
                \State $t_b \gets \text{Time until particle $\widehat x$ changes cell at current effective velocity}$
                \State $\tau \gets \frac{u}{\lambda(\widehat x)}$
                \If{$\tau < t_b$}
                    \State $u \gets 0$
                    \State $\widehat x \gets \widehat x + v_\mathrm{eff} \tau$
                \Else
                    \State $u \gets u - \lambda(\widehat x) t_b$
                    \State $\widehat x \gets \widehat x + v_\mathrm{eff} t_b$
                \EndIf
            \EndWhile
            \State $n \gets n + M_{\ell-1}$
        \EndWhile
    \end{algorithmic}
\end{algorithm}

\begin{algorithm}[htb!]
    \caption{ARC-MLMC: Multilevel estimation of the distribution of a particle after $N$ collisions.}
    \label{alg:arc_mlmc}
    \begin{algorithmic}
        \State Select levels $M_0, M_1, \ldots, M_L$ and number of samples $J_0, J_1, \ldots, J_L$
        \State $Q_\mathrm{MLMC} \gets 0$
        \For{$i = 1$ to $J_0$} \Comment{Estimate $\E[Q_0]$}
            \State Simulate particle $i$ with ARC-MC using $M_0$ (Algorithm~\ref{alg:multi_collision})
            \State $Q_\mathrm{MLMC} \gets Q_\mathrm{MLMC} + \frac{1}{J_0} Q_0^{(i)}$
        \EndFor
        \For{$\ell = 1$ to $L$}
            \For{$i = 1$ to $J_\ell$} \Comment{Estimate $\E[Q_\ell - Q_{\ell-1}]$}
                \State Simulate correlated particle pair $i$ with correlated ARC-MC using $M_\ell$ and $M_{\ell-1}$ (Algorithm~\ref{alg:correlated_arcmc})
                \State $Q_\mathrm{MLMC} \gets Q_\mathrm{MLMC} + \frac{1}{J_\ell} \left(Q_\ell^{(i)} - \widehat Q_{\ell-1}^{(i)}\right)$
            \EndFor
        \EndFor
        \State \textbf{return} $Q_\mathrm{MLMC}$
    \end{algorithmic}
\end{algorithm}

\subsection{Cost analysis and optimal sample allocation}\label{subsec:sample_allocation}

Let us first assume that we have selected $L+1$ levels with parameters $M_0, M_1, \ldots, M_L$. On each level $\ell$, we define by $C_\ell$ the cost to obtain one sample of $Q_\ell$ (for $\ell = 0$) or one sample pair of $(Q_\ell, Q_{\ell-1})$, correlated as in subsection~\ref{subsec:correlated_sampling} (for $\ell > 0$). We also define by $V_\ell$ the variance of the quantity being estimated on level $\ell$, i.e., $V_0 = \Var[Q_0]$ and $V_\ell = \Var[Q_\ell - Q_{\ell-1}]$ for $\ell > 0$. Finally, we define by $J_\ell$ the number of samples (or sample pairs) taken on level $\ell$.

The total cost of the MLMC estimator is given by
\begin{equation}\label{eq:Ctotal}
    C_\mathrm{total} = \sum_{\ell=0}^{L} J_\ell C_\ell,
\end{equation}
and the total variance is given by
\begin{equation}
    V_\mathrm{total} = \sum_{\ell=0}^{L} \frac{V_\ell}{J_\ell}.
\end{equation}

Apart from the small error introduced by~\eqref{eq:Wl-1-approx}, the bias of the MLMC estimator can be controlled by choosing $M_L$. To control the variance $V_\mathrm{total} \le \epsilon^2$ by a specified bound $\epsilon^2$ \emph{when $\{M_\ell\}_\ell$ is fixed}, we need to select a sufficient number of samples per level $\{J_\ell\}_\ell$. The choice of $\{J_\ell\}_\ell$ that minimizes the total cost while satisfying this constraint is given by
\begin{equation}\label{eq:optimal_Nl}
    J_\ell = \frac{1}{\epsilon^2} \sqrt{\frac{V_\ell}{C_\ell}} \sum_{\ell'=0}^{L} \sqrt{V_{\ell'} C_{\ell'}};
\end{equation}
see, e.g., \cite[subsection~1.3]{giles2015multilevel}.

\subsection{A heuristic for level selection}\label{subsec:level_selection}

The remaining question is how to select the parameters $\{M_\ell\}_\ell$. The value $M_L$ is fixed \emph{a priori} based on the bias even though the level $L$ itself is not yet known---following Remark~\ref{rem:QL=Q}, $M_L=1$ is a safe choice, but $M_L>1$ can be computationally beneficial. The user then selects a value $K$ and we consider $2^kM_L$ for $k \in \{1, \ldots, K\}$ as candidate parameters for the other levels\footnote{Our choice to take powers of $2$ here is arbitrary. Other candidate parameters can be treated analogously.}. Out of these $K$ options, we need to select which levels to use and which to omit.

Conceptually, we then compare the resulting cost $C_\mathrm{total}$ for attaining a given variance bound (based on \eqref{eq:Ctotal} and \eqref{eq:optimal_Nl}, and estimating $\{V_\ell\}_\ell$ with a small number of samples) for all $2^K$ possible combinations of parameters out of the $K$ candidates, and select the combination that leads to the lowest cost. In practice, this can be done by computing all $\mathcal O(K^2)$ pairwise variances and costs, and then solving an optimal-path problem through the resulting matrix.

We note that, while the cost of this level selection procedure is usually negligible compared to the cost of the actual MLMC simulation, it can become significant if $K$ is large. In that case, more advanced level selection techniques may be required, such as the heuristic level selection proposed in \cite{mortier2022multilevel}.

\section{Numerical experiments}\label{sec:experiments}

In this section, we will present numerical experiments to evaluate the accuracy and efficiency of ARC-MC and compare it against KDMC \cite{mortier2020kinetic}. We have made our own implementation of the reference kinetic simulation, KDMC, and ARC-MC in C++, parallelized using OpenMP. All the experiments where we report computational times were run on a single Ice Lake node of the local supercomputer VSC. These nodes have two Intel Xeon Platinum 8360Y processors (2.4 GHz, 36 cores each) and 256 GiB of RAM.

As discussed in Remark~\ref{rem:smallMexact}, we use exact sampling of $W$ for $M \le 4$ in all experiments. To ensure a fair comparison, we do this for both the gamma-based and normal approximations to $W$.

We consider the handling of boundary conditions to be out of scope for this paper. All of the experiments are constructed in such a way that boundary effects are negligible. For those particles that do reach the boundary, we simply reflect them back into the domain.

The code we used for the experiments is open-source and is available at \cite{ZQEQOV_2026}.

\subsection{Accuracy of approximation with homogeneous parameters}

In this section, we analyze the accuracy of ARC-MC, assuming that the parameters $\lambda$, $\mu$, and $\sigma$ are constant. We simulate $4 \times 10^{10}$ particles starting at $X(0) = 0$ for a total of $N$ collisions, with $\lambda = N$, $\mu = 0$ and $\sigma = \sqrt{N}$. We use $M = N$ as the parameter in ARC-MC. These parameters are chosen so that the distribution converges to a normal distribution with mean $0$ and variance $2$ as $M$ increases, which makes the results easier to interpret. The domain ranges from $-10$ to $10$, which we discretize into 201 cells.

We compare the results of the new scheme with the true distribution, and we also compare with the KDMC scheme proposed in \cite{mortier2020kinetic} and with a version of ARC-MC that uses $\widetilde W^\mathrm{Normal}$, restricted to positive draws. The KDMC scheme does not normally simulate a fixed number of collisions, but instead simulates for a fixed time. To be able to compare the two schemes, we have slightly modified the KDMC scheme. In particular, for one step of the algorithm, we first execute a single collision as in the exact scheme, then sample the time taken for the remaining $M-1$ collisions from a gamma distribution with the collision rate taken at the current position, and finally use the diffusive step from KDMC to advance the particle for this time.

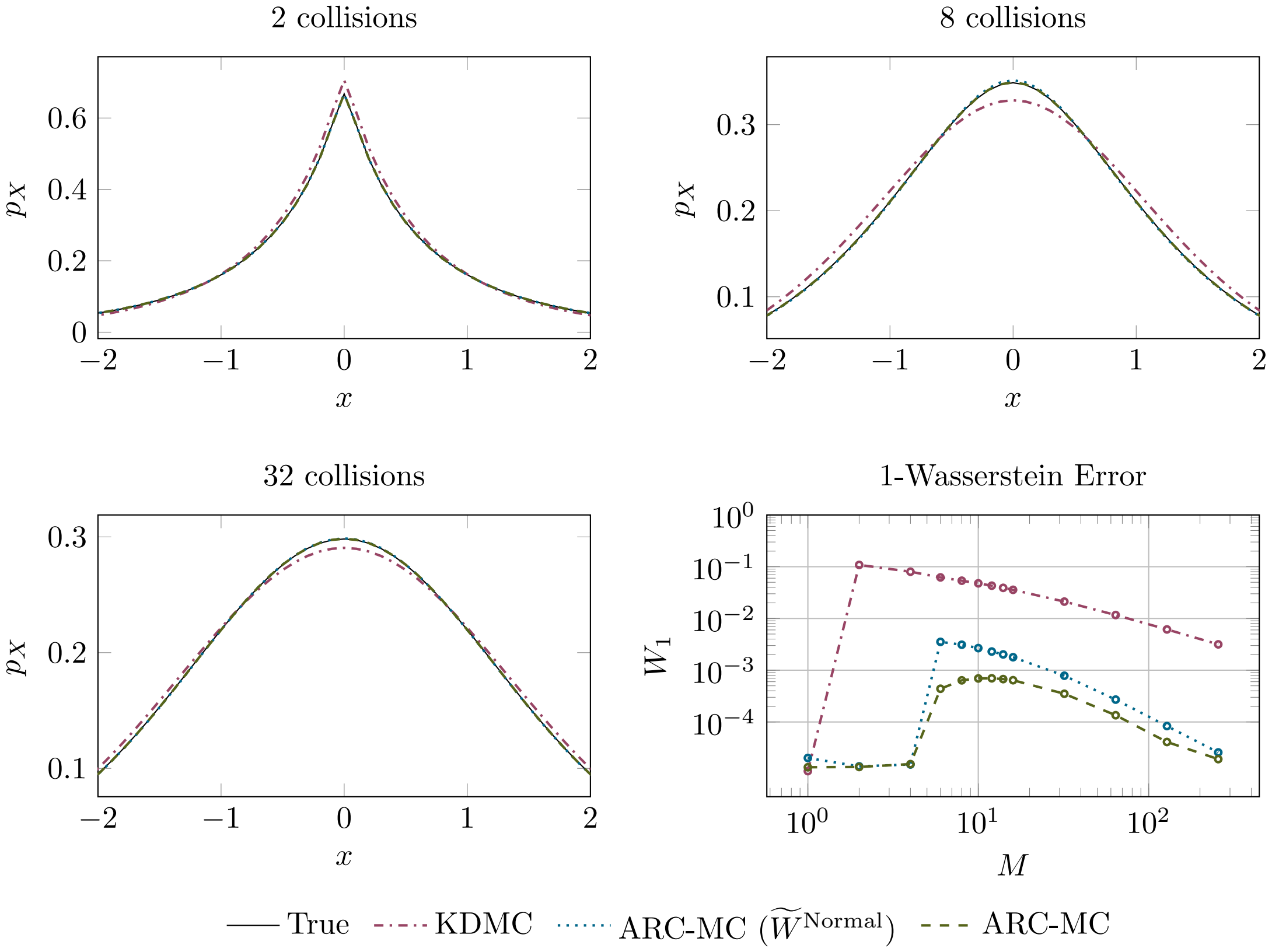
\begin{figure}[htb!]
    \centering
        \begin{tikzpicture}
        
\begin{groupplot}[group style={
        {group size=2 by 2, horizontal sep=2cm, vertical sep=2cm}},name=t1, height=0.3\textwidth, width=0.45\textwidth,legend style={
        transpose legend,
        legend columns=0,
        draw=none }]

    \def\basefolder{./data/homogeneous_test-experiment_vsc_2}

    \nextgroupplot[title=2 collisions, legend to name=grouplegend_homogeneous, xlabel={$x$}, ylabel={$p_X$}, xmin= -2, xmax=2]

            \addplot[black, thin, mark=none] table [x=x, y =true_2, col sep=comma] {\basefolder/output_homogeneous.csv};
            \addlegendentry{True\;\;}
            \addplot[winered, thick, mark=none, dashdotted] table [x=x, y =kdmc_2, col sep=comma] {\basefolder/output_homogeneous.csv};
            \addlegendentry{KDMC\;\;}
            \addplot[orientblue, thick, mark=none, dotted] table [x=x, y =normal_2, col sep=comma] {\basefolder/output_homogeneous.csv};
            \addlegendentry{ARC-MC ($\widetilde W^\mathrm{Normal}$)\;\;}
            \addplot[ferngreen, thick, mark=none, dashed] table [x=x, y =gamma_2, col sep=comma] {\basefolder/output_homogeneous.csv};
            \addlegendentry{ARC-MC}

    \nextgroupplot[title=8 collisions, xlabel={$x$}, ylabel={$p_X$}, xmin= -2, xmax=2]

            \addplot[black, thin, mark=none] table [x=x, y =true_8, col sep=comma] {\basefolder/output_homogeneous.csv};
            \addplot[winered, thick, mark=none, dashdotted] table [x=x, y =kdmc_8, col sep=comma] {\basefolder/output_homogeneous.csv};
            \addplot[orientblue, thick, mark=none, dotted] table [x=x, y =normal_8, col sep=comma] {\basefolder/output_homogeneous.csv};
            \addplot[ferngreen, thick, mark=none, dashed] table [x=x, y =gamma_8, col sep=comma] {\basefolder/output_homogeneous.csv};

    \nextgroupplot[title=32 collisions, xlabel={$x$}, ylabel={$p_X$}, xmin= -2, xmax=2]

            \addplot[black, thin, mark=none] table [x=x, y =true_32, col sep=comma] {\basefolder/output_homogeneous.csv};
            \addplot[winered, thick, mark=none, dashdotted] table [x=x, y =kdmc_32, col sep=comma] {\basefolder/output_homogeneous.csv};
            \addplot[orientblue, thick, mark=none, dotted] table [x=x, y =normal_32, col sep=comma] {\basefolder/output_homogeneous.csv};
            \addplot[ferngreen, thick, mark=none, dashed] table [x=x, y =gamma_32, col sep=comma] {\basefolder/output_homogeneous.csv};

    \nextgroupplot[title=1-Wasserstein Error, xlabel={$M$}, ylabel={$W_1$}, xmode=log, ymode=log, grid=major, ymax=1e-0, ytick={1e-4,1e-3,1e-2,1e-1,1e0}]

            \addplot[winered, thick, mark=o,every mark/.append style={solid, scale=0.5}, dashdotted] table [x=n_collisions, y =w_kdmc, col sep=comma] {\basefolder/output2_homogeneous.csv};
            \addplot[orientblue, thick, mark=o,every mark/.append style={solid, scale=0.5}, dotted] table [x=n_collisions, y =w_normal, col sep=comma] {\basefolder/output2_homogeneous.csv};
            \addplot[ferngreen, thick, mark=o,every mark/.append style={solid, scale=0.5}, dashed] table [x=n_collisions, y =w_gamma, col sep=comma] {\basefolder/output2_homogeneous.csv};

\end{groupplot}

    \node at (6.5,0)
    [below, yshift=-17\pgfkeysvalueof{/pgfplots/every axis title shift}]
    {\ref{grouplegend_homogeneous}};

\end{tikzpicture}
    \caption{Comparison of the true distribution of $X_N$ and the approximations using KDMC, ARC-MC, and a version of ARC-MC that uses $\widetilde W^\mathrm{Normal}$ evaluated on a test case with fixed $\lambda$, $\mu$, and $\sigma$.}
    \label{fig:approximation_homogeneous}
\end{figure}

The result is shown in Figure~\ref{fig:approximation_homogeneous}. These results indicate that ARC-MC is very accurate. It is especially remarkable how ARC-MC is able to accurately capture the distribution even for a small number of collisions\footnote{The exact correspondence for $\le4$ collisions is due to remark~\ref{rem:smallMexact}. For $M$ small but larger than 4, we still outperform KDMC by about two orders of magnitude.}. We also see that using the gamma approximation for $W$ does lead to a significant improvement in the total approximation quality, not just in the approximation of $W$ itself.

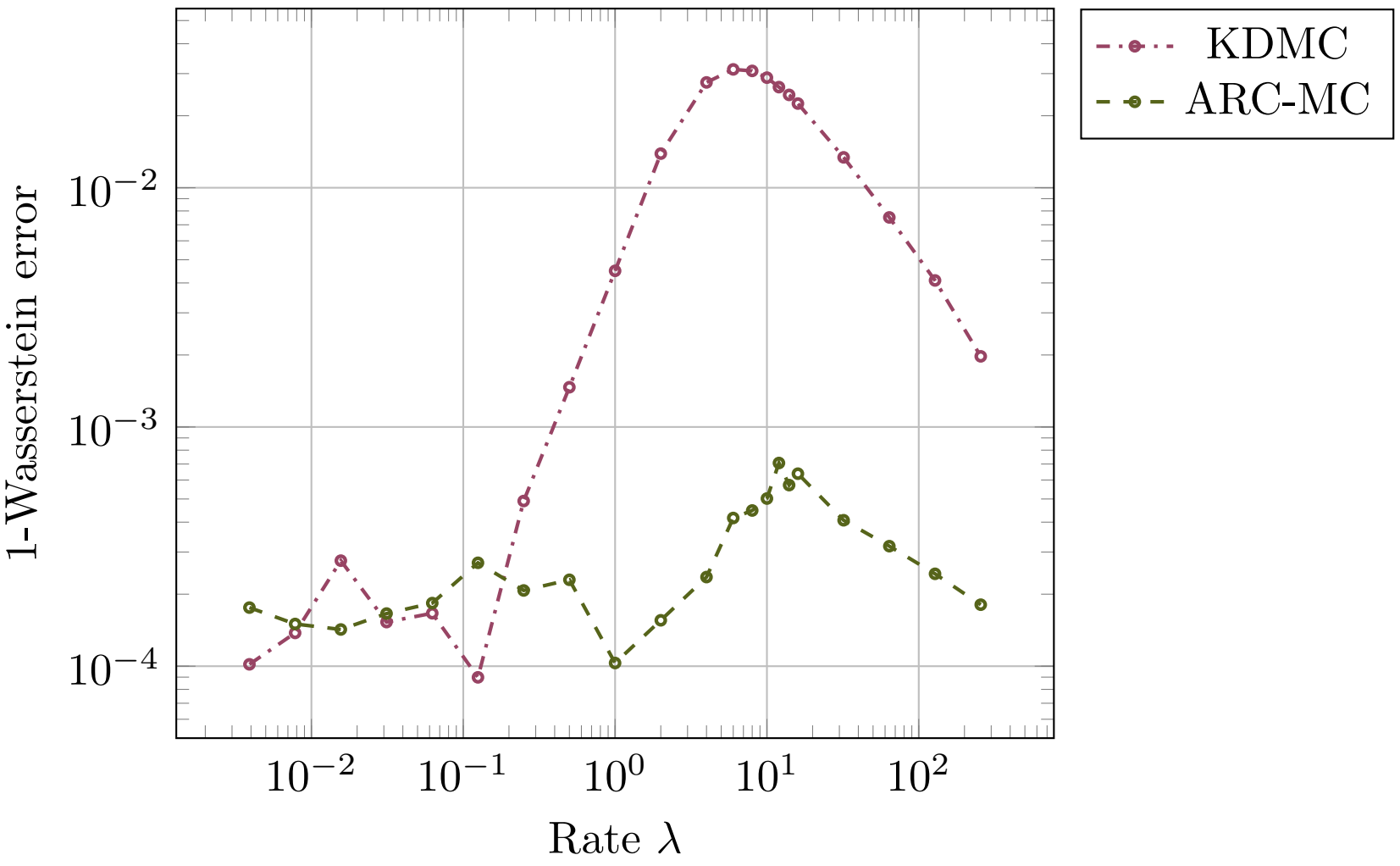
\begin{figure}[htb!]
    \centering
        \begin{tikzpicture}

        \def\basefolder{./data/homogeneous_test_dt-experiment_vsc_1}
        
        \begin{loglogaxis}[xlabel={Rate $\lambda$}, ylabel={1-Wasserstein error}, grid=major, legend pos=outer north east]

                    \addplot[winered, thick, mark=o,every mark/.append style={solid, scale=0.5}, dashdotted] table [x=rate, y =w_kdmc, col sep=comma] {\basefolder/output2_homogeneous_dt.csv};
                    \addlegendentry{KDMC}
                    \addplot[ferngreen, thick, mark=o,every mark/.append style={solid, scale=0.5}, dashed] table [x=rate, y =w_gamma, col sep=comma] {\basefolder/output2_homogeneous_dt.csv};
                    \addlegendentry{ARC-MC}

        \end{loglogaxis}

\end{tikzpicture}
    \caption{Comparison of the true distribution of $X(t=1)$ and the approximations using KDMC and ARC-MC for a fixed timestep $\Delta t = 1$ and varying rates $\lambda$.}
    \label{fig:approximation_homogeneous_fixed_time}
\end{figure}

To make sure that the improvement over KDMC is not just due to the different way of simulating a fixed number of collisions instead of a fixed time, we have also implemented a version where we modify our scheme to use fixed timesteps. This is accomplished by first sampling the number of collisions in the time interval from a Poisson distribution, and then using ARC-MC to advance the particle for this number of collisions. Because the timestep does not necessarily end at a collision, we also sample the time between the last collision and the end of the interval from a beta distribution and simulate the particle kinetically in this final interval. We use the parameters $\Delta t = 1$, $\sigma = \sqrt{\lambda}$, $\mu = 0$ and estimate the distributions with $10^8$ particles. The results of this experiment are shown in Figure~\ref{fig:approximation_homogeneous_fixed_time}. It is clear that also when using fixed timesteps, our scheme is significantly more accurate than KDMC.

\subsection{Accuracy of approximation with spatially dependent parameters}

In this section, we analyze the accuracy of ARC-MC if the parameters $\lambda$, $\mu$, and $\sigma$ depend on the position of the particle. We expect that the results will strongly depend on how much the parameters change over the distance traveled in $M$ collisions. This is obviously affected by the heterogeneity of the parameters, but it is also affected by the magnitude of the parameters themselves. A higher collision rate $\lambda$ means that the particle will travel a shorter distance in $M$ collisions, which should lead to a smaller error for fixed inhomogeneity. Similarly, a smaller variance $\sigma^2$ or a smaller mean $|\mu|$ means that the particle will travel a shorter distance and should equally lead to a smaller error.

As discussed in section~\ref{subsec:spatially_dependent}, the heterogeneity of $\mu$ and $\sigma$ is not taken into account in our scheme, which means that we expect that this will be one of the main sources of error. Conversely, the heterogeneity of $\lambda$ is taken into account, and we expect ARC-MC to perform much better than KDMC in this case. We will compare ARC-MC against KDMC for three backgrounds: one where only $\lambda$ varies spatially, one where only $\mu$ and $\sigma$ vary spatially, and one where all three parameters vary spatially.

\begin{figure}[htb!]
    \centering
        \begin{tikzpicture}
        
\begin{groupplot}[group style={
        {group size=2 by 3, horizontal sep=2cm, vertical sep=2cm}},name=t1, height=0.3\textwidth, width=0.45\textwidth,legend style={
        transpose legend,
        legend columns=0,
        draw=none }]

    \def\basefolder{./data/heterogeneous_test2-experiment_vsc_2}

    \nextgroupplot[title={$M=2$}, legend to name=grouplegend_heterogeneous1, xlabel={$x$}, ylabel={$p_X$},xmin=-2.5, xmax=2.5]

        \addplot[black, thin, mark=none] table [x=x, y =true, col sep=comma] {\basefolder/output_heterogeneous.csv};
        \addlegendentry{True\;\;}

        \addplot[ferngreen, thick, mark=none, dashed] table [x=x, y ={gamma_2}, col sep=comma] {\basefolder/output_heterogeneous.csv};
        \addlegendentry{ARC-MC\;\;}

        \addplot[winered, thick, mark=none, dashdotted] table [x=x, y ={kdmc_2}, col sep=comma] {\basefolder/output_heterogeneous.csv};
        \addlegendentry{KDMC}

    \nextgroupplot[title={$M=16$}, xlabel={$x$}, ylabel={$p_X$},xmin=-2.5, xmax=2.5]

        \addplot[black, thin, mark=none] table [x=x, y =true, col sep=comma] {\basefolder/output_heterogeneous.csv};
        \addplot[ferngreen, thick, mark=none, dashed] table [x=x, y ={gamma_16}, col sep=comma] {\basefolder/output_heterogeneous.csv};
        \addplot[winered, thick, mark=none, dashdotted] table [x=x, y ={kdmc_16}, col sep=comma] {\basefolder/output_heterogeneous.csv};
    \nextgroupplot[title={$M=64$}, xlabel={$x$}, ylabel={$p_X$},xmin=-2.5, xmax=2.5]

        \addplot[black, thick, mark=none] table [x=x, y =true, col sep=comma] {\basefolder/output_heterogeneous.csv};
        \addplot[ferngreen, thick, mark=none, dashed] table [x=x, y ={gamma_64}, col sep=comma] {\basefolder/output_heterogeneous.csv};
        \addplot[winered, thick, mark=none, dashdotted] table [x=x, y ={kdmc_64}, col sep=comma] {\basefolder/output_heterogeneous.csv};

    \nextgroupplot[title={$M=512$}, xlabel={$x$}, ylabel={$p_X$},xmin=-2.5, xmax=2.5]

        \addplot[black, thick, mark=none] table [x=x, y =true, col sep=comma] {\basefolder/output_heterogeneous.csv};
        \addplot[ferngreen, thick, mark=none, dashed] table [x=x, y ={gamma_512}, col sep=comma] {\basefolder/output_heterogeneous.csv};
        \addplot[winered, thick, mark=none, dashdotted] table [x=x, y ={kdmc_512}, col sep=comma] {\basefolder/output_heterogeneous.csv};

    \nextgroupplot[title=Speedup w.r.t. exact sim., xlabel={$M$}, ylabel={Speedup}, xmode=log, ymode=log, grid=major]

        % \addplot[black, thick, mark=none] table [x=M, y =t_true, col sep=comma] {data/heterogeneous_run_data.csv};
        \addplot[ferngreen, thick, mark=o,every mark/.append style={solid, scale=0.5},dashed] table [x=M, y expr={\thisrow{t_true}/\thisrow{t_gamma}}, col sep=comma] {\basefolder/output2_heterogeneous.csv};
        \addplot[winered, thick, mark=o,every mark/.append style={solid, scale=0.5},dashdotted] table [x=M, y expr={\thisrow{t_true}/\thisrow{t_kdmc}}, col sep=comma] {\basefolder/output2_heterogeneous.csv};

    \nextgroupplot[title=1-Wasserstein error, xlabel={$M$}, ylabel={$W_1$}, xmode=log, ymode=log, grid=major, ymax=1e-0, ytick={1e-6,1e-5,1e-4,1e-3,1e-2,1e-1}]

        \addplot[ferngreen, thick, mark=o,every mark/.append style={solid, scale=0.5}, dashed] table [x=M, y =w_gamma, col sep=comma] {\basefolder/output2_heterogeneous.csv};
        \addplot[winered, thick, mark=o,every mark/.append style={solid, scale=0.5},dashdotted] table [x=M, y =w_kdmc, col sep=comma] {\basefolder/output2_heterogeneous.csv};

\end{groupplot}

    \node at (6.5,0)
    [below, yshift=-32\pgfkeysvalueof{/pgfplots/every axis title shift}]
    {\ref{grouplegend_heterogeneous1}};

\end{tikzpicture}
    \caption{Comparison of the true distribution of $X_N$ and the approximations using KDMC and ARC-MC using spatially dependent $\lambda(x)$ and constant $\mu$, and $\sigma$. The top two rows show the distributions for different values of $M$, while the bottom row shows the speedup w.r.t the exact scheme and the 1-Wasserstein distance between the true distribution and the approximations as a function of $M$.}
    \label{fig:approximation_lambda_heterogeneous}
\end{figure}
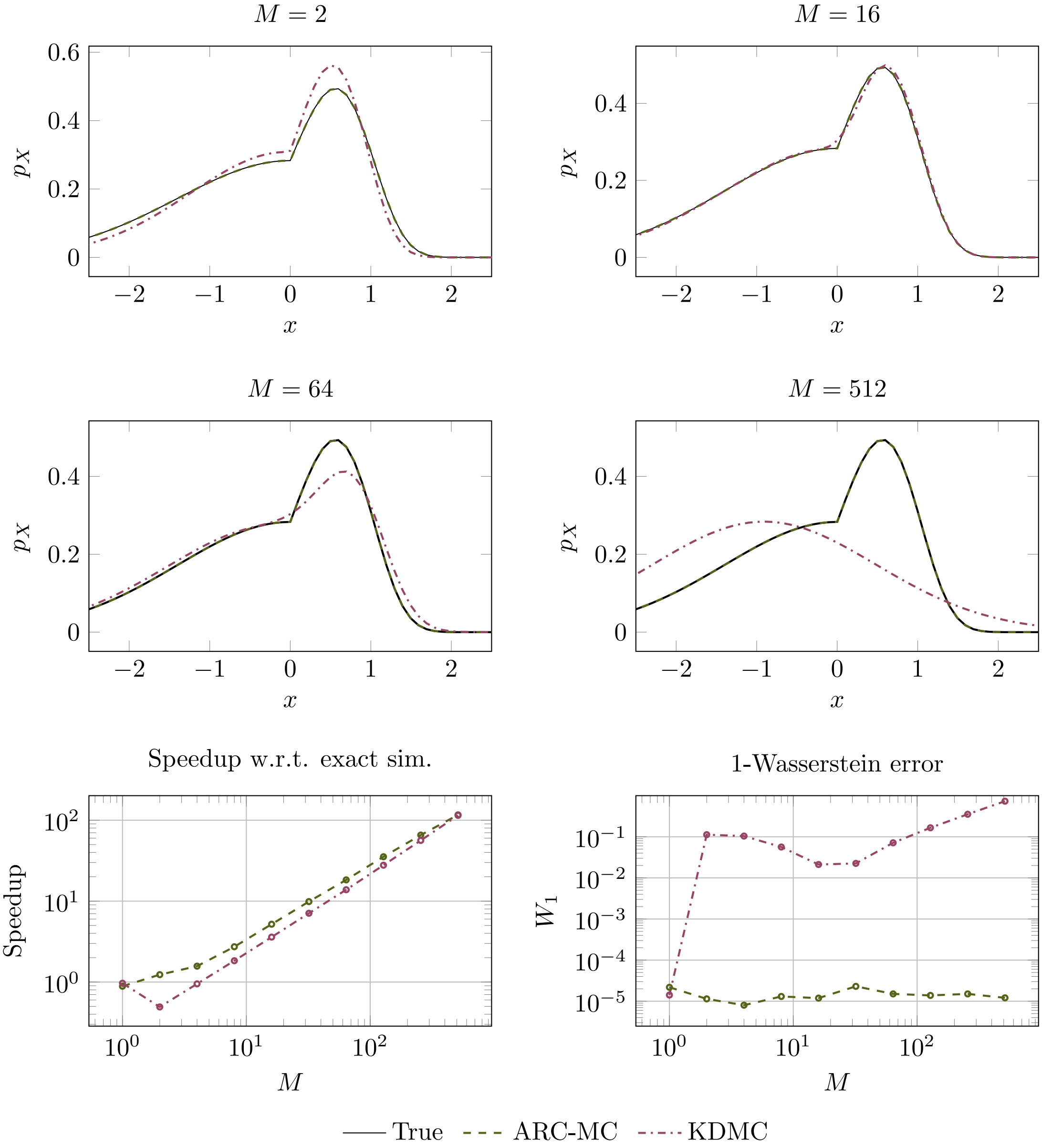

\paragraph{Experiment 1: Spatially dependent $\lambda$ and constant $\mu$ and $\sigma$.}
In the first experiment, we take as parameters $\lambda(x) = 512$ if $x \le 0$ and $\lambda(x) = 512 (1 + 2 x)$ if $x > 0$, $\mu = 0$, and $\sigma^2 = 512$. This will be simulated with $10^{10}$ particles starting at $X_0 = 0$ for $N = 512$ collisions on a domain from $-10$ to $10$, discretized into 201 cells. The results are shown in Figure~\ref{fig:approximation_lambda_heterogeneous}. It should be immediately clear that the asymmetry in $\lambda$ leads to a highly non-symmetric distribution of the particle position and even though $N$ is high, the true distribution is far from a normal distribution, making it a challenging test case. Despite this, ARC-MC is able to accurately capture the distribution of the particle position for a wide range of $M$ values. In fact, the bias of ARC-MC appears to be smaller than the noise level, and the method shows no signs of struggle despite the heterogeneous background where we would have expected some error. KDMC, on the other hand, struggles to capture the heterogeneous nature of the problem. The error initially increases and then decreases again as $M$ increases, but for large $M$, the error due to the heterogeneity takes over and the error starts to grow again.

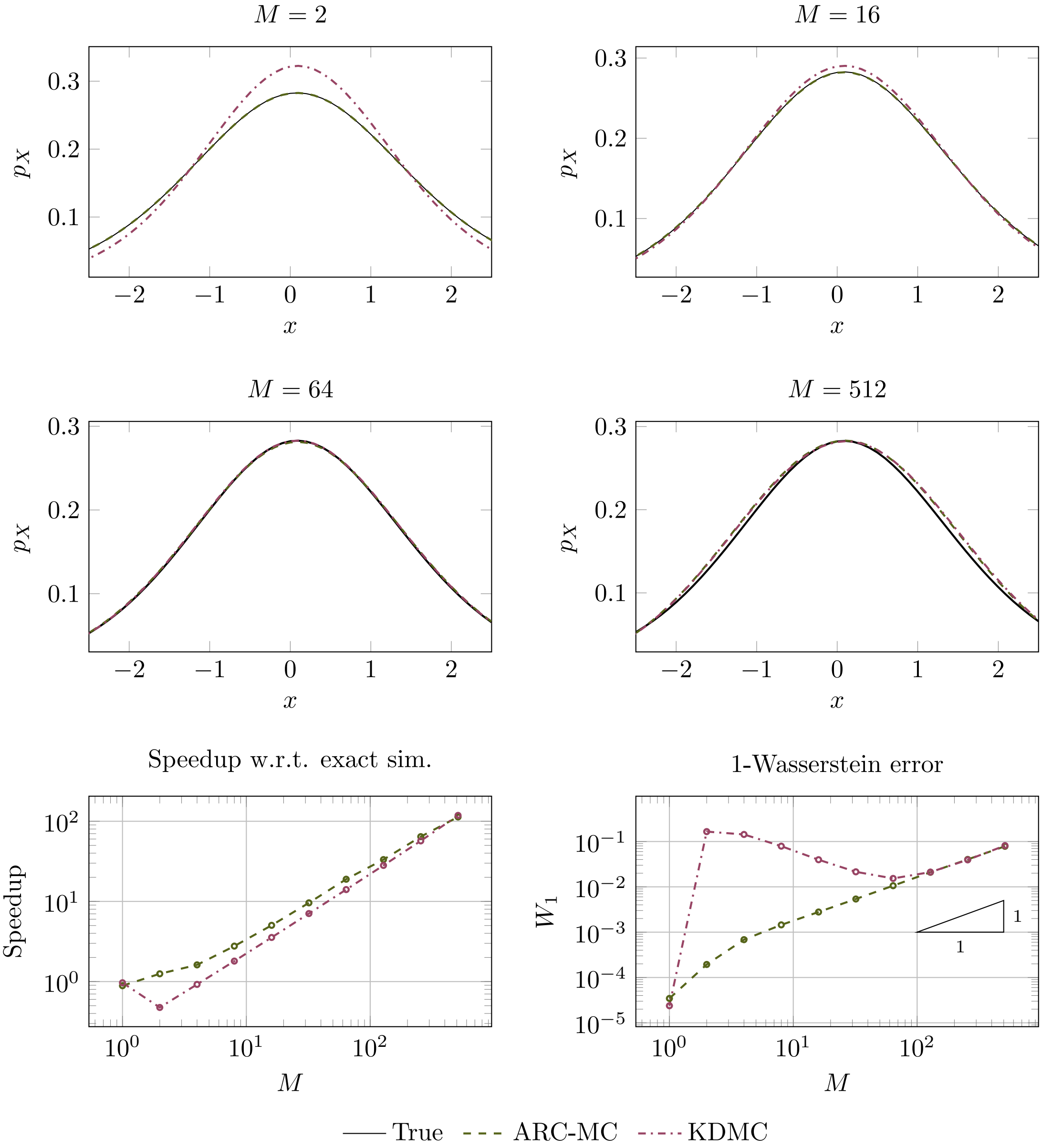
\begin{figure}[htb!]
    \centering
        \begin{tikzpicture}
        
\begin{groupplot}[group style={
        {group size=2 by 3, horizontal sep=2cm, vertical sep=2cm}},name=t1, height=0.3\textwidth, width=0.45\textwidth,legend style={
        transpose legend,
        legend columns=0,
        draw=none }]

    \def\basefolder{./data/experiment5.2-heterogeneous_mu_sigma-experiment_m33c20n1_1}

    \nextgroupplot[title={$M=2$}, legend to name=grouplegend_heterogeneous1, xlabel={$x$}, ylabel={$p_X$},xmin=-2.5, xmax=2.5]

        \addplot[black, thin, mark=none] table [x=x, y =true, col sep=comma] {\basefolder/output_heterogeneous.csv};
        \addlegendentry{True\;\;}

        \addplot[ferngreen, thick, mark=none, dashed] table [x=x, y ={gamma_2}, col sep=comma] {\basefolder/output_heterogeneous.csv};
        \addlegendentry{ARC-MC\;\;}

        \addplot[winered, thick, mark=none, dashdotted] table [x=x, y ={kdmc_2}, col sep=comma] {\basefolder/output_heterogeneous.csv};
        \addlegendentry{KDMC}

    \nextgroupplot[title={$M=16$}, xlabel={$x$}, ylabel={$p_X$},xmin=-2.5, xmax=2.5]

        \addplot[black, thin, mark=none] table [x=x, y =true, col sep=comma] {\basefolder/output_heterogeneous.csv};
        \addplot[ferngreen, thick, mark=none, dashed] table [x=x, y ={gamma_16}, col sep=comma] {\basefolder/output_heterogeneous.csv};
        \addplot[winered, thick, mark=none, dashdotted] table [x=x, y ={kdmc_16}, col sep=comma] {\basefolder/output_heterogeneous.csv};
    \nextgroupplot[title={$M=64$}, xlabel={$x$}, ylabel={$p_X$},xmin=-2.5, xmax=2.5]

        \addplot[black, thick, mark=none] table [x=x, y =true, col sep=comma] {\basefolder/output_heterogeneous.csv};
        \addplot[ferngreen, thick, mark=none, dashed] table [x=x, y ={gamma_64}, col sep=comma] {\basefolder/output_heterogeneous.csv};
        \addplot[winered, thick, mark=none, dashdotted] table [x=x, y ={kdmc_64}, col sep=comma] {\basefolder/output_heterogeneous.csv};

    \nextgroupplot[title={$M=512$}, xlabel={$x$}, ylabel={$p_X$},xmin=-2.5, xmax=2.5]

        \addplot[black, thick, mark=none] table [x=x, y =true, col sep=comma] {\basefolder/output_heterogeneous.csv};
        \addplot[ferngreen, thick, mark=none, dashed] table [x=x, y ={gamma_512}, col sep=comma] {\basefolder/output_heterogeneous.csv};
        \addplot[winered, thick, mark=none, dashdotted] table [x=x, y ={kdmc_512}, col sep=comma] {\basefolder/output_heterogeneous.csv};

    \nextgroupplot[title=Speedup w.r.t. exact sim., xlabel={$M$}, ylabel={Speedup}, xmode=log, ymode=log, grid=major]

        % \addplot[black, thick, mark=none] table [x=M, y =t_true, col sep=comma] {data/heterogeneous_run_data.csv};
        \addplot[ferngreen, thick, mark=o,every mark/.append style={solid, scale=0.5},dashed] table [x=M, y expr={\thisrow{t_true}/\thisrow{t_gamma}}, col sep=comma] {\basefolder/output2_heterogeneous.csv};
        \addplot[winered, thick, mark=o,every mark/.append style={solid, scale=0.5},dashdotted] table [x=M, y expr={\thisrow{t_true}/\thisrow{t_kdmc}}, col sep=comma] {\basefolder/output2_heterogeneous.csv};

    \nextgroupplot[title=1-Wasserstein error, xlabel={$M$}, ylabel={$W_1$}, xmode=log, ymode=log, grid=major, ymax=1e-0, ytick={1e-6,1e-5,1e-4,1e-3,1e-2,1e-1}]

        \addplot[ferngreen, thick, mark=o,every mark/.append style={solid, scale=0.5}, dashed] table [x=M, y =w_gamma, col sep=comma] {\basefolder/output2_heterogeneous.csv};
        \addplot[winered, thick, mark=o,every mark/.append style={solid, scale=0.5},dashdotted] table [x=M, y =w_kdmc, col sep=comma] {\basefolder/output2_heterogeneous.csv};

        \draw[thin, black]
            (axis cs:1e2,1e-3)
            -- node[below, font=\scriptsize] {$1$} (axis cs:5e2,1e-3)
            -- node[right, font=\scriptsize] {$1$} (axis cs:5e2,5e-3)
            -- node[above left, font=\scriptsize] {} cycle;

\end{groupplot}

    \node at (6.5,0)
    [below, yshift=-32\pgfkeysvalueof{/pgfplots/every axis title shift}]
    {\ref{grouplegend_heterogeneous1}};

\end{tikzpicture}
    \caption{Comparison of the true distribution of $X_N$ and the approximations using KDMC and ARC-MC using constant $\lambda$ and spatially dependent $\mu(x)$, and $\sigma(x)$. The top two rows show the distributions for different values of $M$, while the bottom row shows the speedup w.r.t the exact scheme and the 1-Wasserstein distance between the true distribution and the approximations as a function of $M$.}
    \label{fig:approximation_musigma_heterogeneous}
\end{figure}

\paragraph{Experiment 2: Constant $\lambda$ and spatially dependent $\mu$ and $\sigma$.}
In the second experiment, we set $\lambda = 512$, $\mu(x) = 0.1 + 0.1 x$, and $\sigma^2(x) = 512 (1 + 0.1 x^2)$. The other parameters are the same as in the previous experiment. The results are shown in Figure~\ref{fig:approximation_musigma_heterogeneous}. The results for KDMC are very similar to the previous experiment, but ARC-MC now clearly shows some error due to the heterogeneity of $\mu$ and $\sigma$. For large $M$, ARC-MC and KDMC have a very similar error and both seem to agree with the $\mathcal O(M)$ error we postulated.

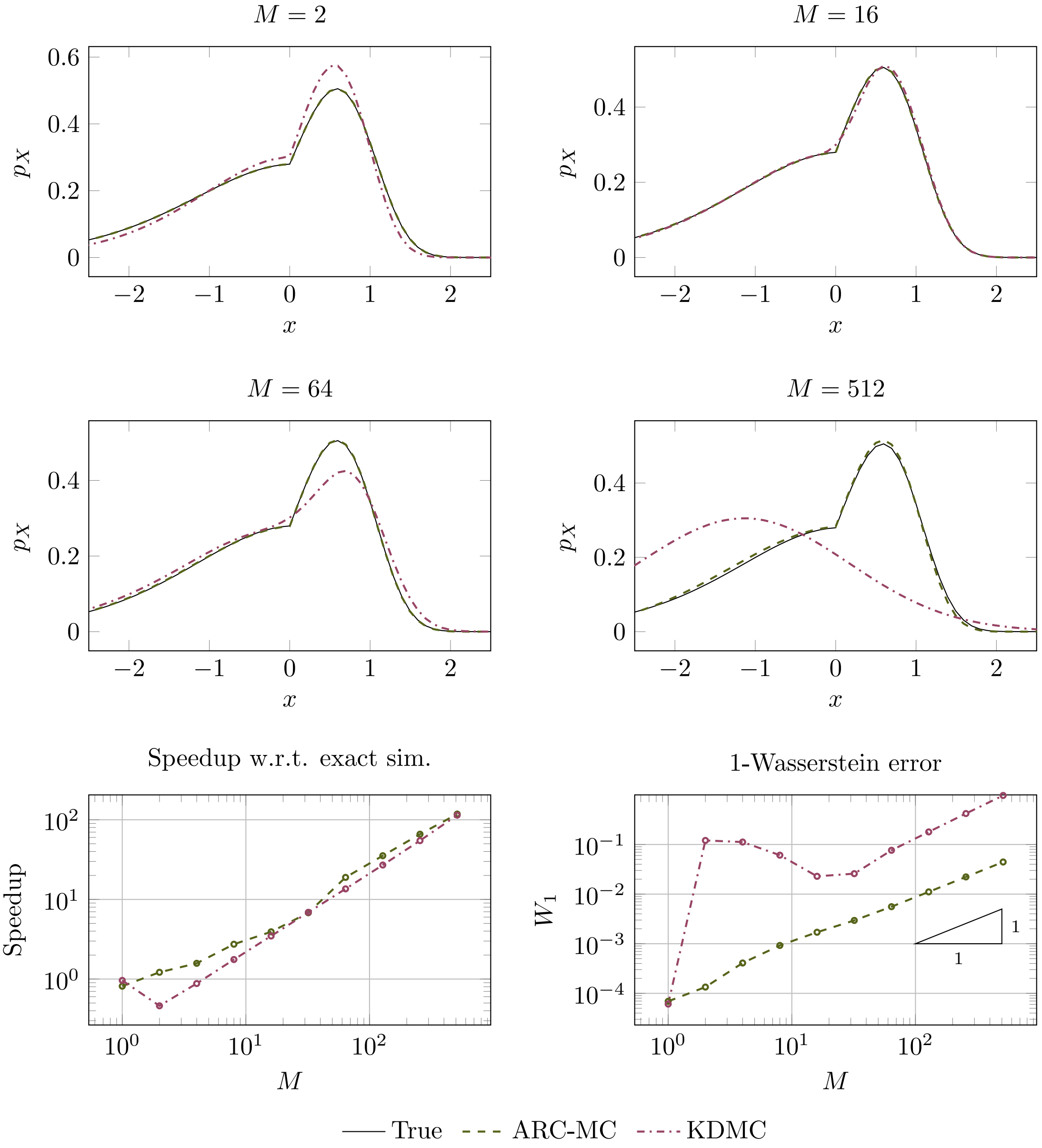
\begin{figure}[htb!]
    \centering
        \begin{tikzpicture}

    \def\basefolder{./data/heterogeneous_test-experiment_vsc_2}
        
\begin{groupplot}[group style={
        {group size=2 by 3, horizontal sep=2cm, vertical sep=2cm}},name=t1, height=0.3\textwidth, width=0.45\textwidth,legend style={
        transpose legend,
        legend columns=0,
        draw=none }]

    \nextgroupplot[title={$M=2$}, legend to name=grouplegend_heterogeneous2, xlabel={$x$}, ylabel={$p_X$},xmin=-2.5, xmax=2.5]

        \addplot[black, thin, mark=none] table [x=x, y =true, col sep=comma] {\basefolder/output_heterogeneous.csv};
        \addlegendentry{True\;\;}

        \addplot[ferngreen, thick, mark=none, dashed] table [x=x, y ={gamma_2}, col sep=comma] {\basefolder/output_heterogeneous.csv};
        \addlegendentry{ARC-MC\;\;}

        \addplot[winered, thick, mark=none, dashdotted] table [x=x, y ={kdmc_2}, col sep=comma] {\basefolder/output_heterogeneous.csv};
        \addlegendentry{KDMC}

    \nextgroupplot[title={$M=16$}, xlabel={$x$}, ylabel={$p_X$},xmin=-2.5, xmax=2.5]

        \addplot[black, thin, mark=none] table [x=x, y =true, col sep=comma] {\basefolder/output_heterogeneous.csv};
        \addplot[ferngreen, thick, mark=none, dashed] table [x=x, y ={gamma_16}, col sep=comma] {\basefolder/output_heterogeneous.csv};
        \addplot[winered, thick, mark=none, dashdotted] table [x=x, y ={kdmc_16}, col sep=comma] {\basefolder/output_heterogeneous.csv};
    \nextgroupplot[title={$M=64$}, xlabel={$x$}, ylabel={$p_X$},xmin=-2.5, xmax=2.5]

        \addplot[black, thin, mark=none] table [x=x, y =true, col sep=comma] {\basefolder/output_heterogeneous.csv};
        \addplot[ferngreen, thick, mark=none, dashed] table [x=x, y ={gamma_64}, col sep=comma] {\basefolder/output_heterogeneous.csv};
        \addplot[winered, thick, mark=none, dashdotted] table [x=x, y ={kdmc_64}, col sep=comma] {\basefolder/output_heterogeneous.csv};

    \nextgroupplot[title={$M=512$}, xlabel={$x$}, ylabel={$p_X$},xmin=-2.5, xmax=2.5]

        \addplot[black, thin, mark=none] table [x=x, y =true, col sep=comma] {\basefolder/output_heterogeneous.csv};
        \addplot[ferngreen, thick, mark=none, dashed] table [x=x, y ={gamma_512}, col sep=comma] {\basefolder/output_heterogeneous.csv};
        \addplot[winered, thick, mark=none, dashdotted] table [x=x, y ={kdmc_512}, col sep=comma] {\basefolder/output_heterogeneous.csv};

    \nextgroupplot[title=Speedup w.r.t. exact sim., xlabel={$M$}, ylabel={Speedup}, xmode=log, ymode=log, grid=major]

        % \addplot[black, thick, mark=none] table [x=M, y =t_true, col sep=comma] {\basefolder/heterogeneous_run_data.csv};
        \addplot[ferngreen, thick, mark=o,every mark/.append style={solid, scale=0.5}, dashed] table [x=M, y expr={\thisrow{t_true}/\thisrow{t_gamma}}, col sep=comma] {\basefolder/output2_heterogeneous.csv};
        \addplot[winered, thick, mark=o,every mark/.append style={solid, scale=0.5},dashdotted] table [x=M, y expr={\thisrow{t_true}/\thisrow{t_kdmc}}, col sep=comma] {\basefolder/output2_heterogeneous.csv};

    \nextgroupplot[title=1-Wasserstein error, xlabel={$M$}, ylabel={$W_1$}, xmode=log, ymode=log, grid=major, ymax=1e-0, ytick={1e-6,1e-5,1e-4,1e-3,1e-2,1e-1}]

        \addplot[ferngreen, thick, mark=o, every mark/.append style={solid, scale=0.5}, dashed] table [x=M, y =w_gamma, col sep=comma] {\basefolder/output2_heterogeneous.csv};
        \addplot[winered, thick, mark=o,every mark/.append style={solid, scale=0.5},dashdotted] table [x=M, y =w_kdmc, col sep=comma] {\basefolder/output2_heterogeneous.csv};
        \draw[thin, black]
            (axis cs:1e2,1e-3)
            -- node[below, font=\scriptsize] {$1$} (axis cs:5e2,1e-3)
            -- node[right, font=\scriptsize] {$1$} (axis cs:5e2,5e-3)
            -- node[above left, font=\scriptsize] {} cycle;

\end{groupplot}

    \node at (6.5,0)
    [below, yshift=-32\pgfkeysvalueof{/pgfplots/every axis title shift}]
    {\ref{grouplegend_heterogeneous2}};

\end{tikzpicture}
    \caption{Comparison of the true distribution of $X_N$ and the approximations using KDMC and ARC-MC using spatially dependent parameters $\lambda(x)$, $\mu(x)$, and $\sigma(x)$. The top two rows show the distributions for different values of $M$, while the bottom row shows the speedup w.r.t the exact scheme and the 1-Wasserstein distance between the true distribution and the approximations as a function of $M$.}
    \label{fig:approximation_fully_heterogeneous}
\end{figure}

\paragraph{Experiment 3: Spatially dependent $\mu$, $\sigma$, and $\lambda$.}
In the third experiment, we combine the previous two experiments, with $\lambda(x) = 512$ if $x \le 0$, $\lambda(x) = 512 (1 + 2 x)$ if $x > 0$, $\mu(x) = 0.1 + 0.1 x$, and $\sigma^2(x) = 512 (1 + 0.1 x^2)$. The results are shown in Figure~\ref{fig:approximation_fully_heterogeneous}. The results clearly show that even when $\mu$ and $\sigma$ are spatially dependent, ARC-MC is still able to take highly heterogeneous $\lambda$ into account. In this challenging test case with highly heterogeneous $\lambda$, ARC-MC has a significantly lower bias than KDMC.

Finally, let us discuss the computational efficiency of ARC-MC. One may expect ARC-MC to be less efficient than KDMC. After all, it needs to take more samples from more complicated distributions. It also takes the collision rate $\lambda(x)$ into account for each cell the particle crosses, while KDMC only needs to know the parameters at the starting position and in the middle of the diffusive step. To compensate for this, ARC-MC requires fewer steps, because it can keep doing large steps of $M$ collisions, rather than switching between kinetic and diffusive steps. In practice, we have found that ARC-MC is actually slightly more efficient than KDMC and, of course, both schemes are orders of magnitude more efficient than the exact kinetic scheme for large $M$.

\subsection{Multilevel Monte Carlo results}

We now discuss the results of the MLMC scheme. We use a similar background as in the previous section, with $\lambda(x) = 512$ if $x \le 0$ and $\lambda(x) = 512 (1 + a x)$ if $x > 0$, $\mu(x) = 0.1 + 0.05 a x$, and $\sigma^2(x) = 512 (1 + 0.05 a x^2)$, where $a$ is a parameter that controls the heterogeneity. We will run the test case for a range of values of $a$ to see how this affects the performance of the multilevel scheme. We simulate the particles starting at $X_0 = 0$ for $N = 1024$ collisions on a domain from $-10$ to $10$, discretized into 201 cells. We initially estimate the variance of each level using $10^4$ particles per level and then select the number of particles per level to achieve a maximum variance of $10^{-6}$. Since we are actually estimating multiple quantities of interest (a density distribution), this also results in multiple estimated variances. For the level selection, we will consider the maximum of each quantity of interest. We always use $M = 1$ at the finest level $\ell=L$ as discussed in Remark~\ref{rem:QL=Q}, so that the only remaining bias compared to the exact kinetic scheme is the small error introduced by~\eqref{eq:Wl-1-approx}.

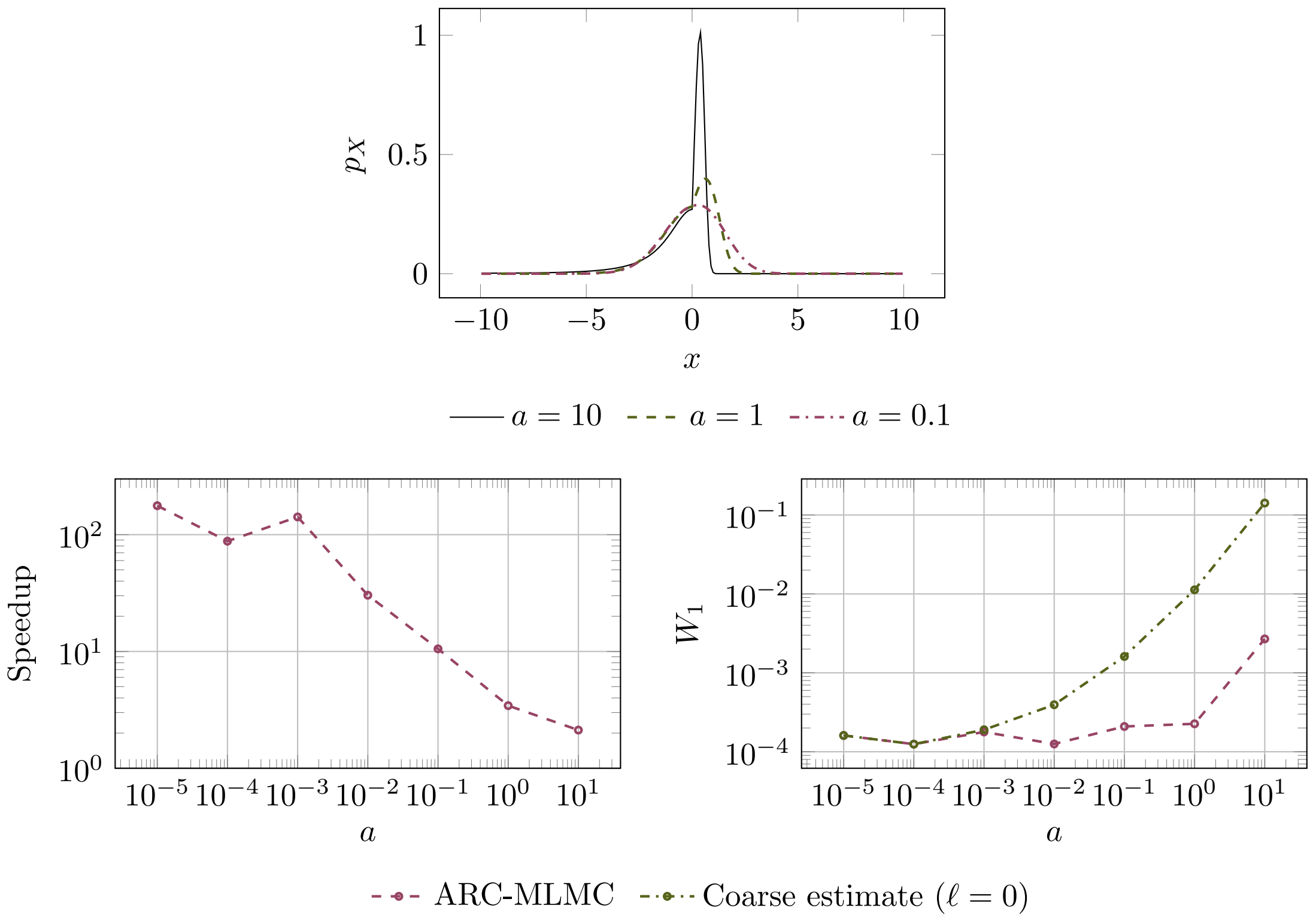
\begin{figure}[htb!]
    \centering
        \begin{tikzpicture}

\begin{groupplot}[group style={
        {group size=2 by 2, horizontal sep=2cm, vertical sep=2cm}},name=t2, height=0.3\textwidth, width=0.45\textwidth,legend style={
        transpose legend,
        legend columns=0,
        draw=none }]

        \nextgroupplot[xshift=0cm, xshift=0.225\textwidth, xlabel={$x$}, ylabel={$p_X$}, legend to name=grouplegend_different_a]

            \addplot[black, thin, mark=none] table [x=bin_center, y =sl_a_10_b_512, col sep=comma] {data/multilevel_results.csv};
            \addlegendentry{$a = 10\;\;$}

            \addplot[ferngreen, thick, mark=none, dashed] table [x=bin_center, y =sl_a_1_b_512, col sep=comma] {data/multilevel_results.csv};
            \addlegendentry{$a = 1\;\;$}

            \addplot[winered, thick, mark=none, dashdotted] table [x=bin_center, y =sl_a_0.1_b_512, col sep=comma] {data/multilevel_results.csv};
            \addlegendentry{$a = 0.1$}

        \nextgroupplot[group/empty plot]

        % \nextgroupplot[xlabel={$x$}, ylabel={Multilevel - Single level}]

        %     \addplot[black, thin, mark=none] table [x=bin_center, y expr=\thisrow{ml_a_10_b_512}-\thisrow{sl_a_10_b_512}, col sep=comma] {data/multilevel_results.csv};

        %     \addplot[ferngreen, thick, mark=none, dashed] table [x=bin_center, y expr=\thisrow{ml_a_1_b_512}-\thisrow{sl_a_1_b_512}, col sep=comma] {data/multilevel_results.csv};

        %     \addplot[winered, thick, mark=none, dashdotted] table [x=bin_center, y expr=\thisrow{ml_a_0.1_b_512}-\thisrow{sl_a_0.1_b_512}, col sep=comma] {data/multilevel_results.csv};
        
        \nextgroupplot[xshift=-0cm, xshift=-0.225\textwidth, xlabel={$a$}, ylabel={Speedup}, grid=major, ymin=1, ymax=3e2, xmode=log, ymode=log]

            \addplot[winered, thick, dashed, mark=o,every mark/.append style={solid, scale=0.5}] table [x=a, y expr={\thisrow{sl_cost}/\thisrow{ml_cost}}, col sep=comma] {data/multilevel_results2.csv};
        
        \nextgroupplot[xshift=-0cm, xshift=-0.225\textwidth, xlabel={$a$}, ylabel={$W_1$}, grid=major, xmode=log, ymode=log, legend to name=grouplegend_mlmc_v_coarse]

            \addplot[winered, thick, dashed, mark=o,every mark/.append style={solid, scale=0.5}] table [x=a, y=w_ml, col sep=comma] {data/multilevel_results2.csv};
            \addlegendentry{ARC-MLMC\;\;}

            \addplot[ferngreen, thick, dashdotted, mark=o,every mark/.append style={solid, scale=0.5}] table [x=a, y=w_sl, col sep=comma] {data/multilevel_results2.csv};
            \addlegendentry{Coarse estimate ($\ell=0$)}
\end{groupplot}

    \node at (6.5,0)
    [below, yshift=-2\pgfkeysvalueof{/pgfplots/every axis title shift}]
    {\ref{grouplegend_different_a}};

    \node at (6.5,0)
    [below, yshift=-17\pgfkeysvalueof{/pgfplots/every axis title shift}]
    {\ref{grouplegend_mlmc_v_coarse}};

\end{tikzpicture}
    \caption{On top, the distribution of the particles as estimated by the exact scheme for different values of~$a$. On the bottom left, the speedup of the multilevel scheme over the exact kinetic scheme as a function of the heterogeneity parameter $a$. On the bottom right, the 1-Wasserstein error of the multilevel scheme and of the coarse, level-0 estimation before multilevel correction.}
    \label{fig:multilevel_speedup}
\end{figure}

The speedup of the multilevel scheme over the exact kinetic scheme as well as the 1-Wasserstein error of the multilevel scheme and its coarsest level are shown in Figure~\ref{fig:multilevel_speedup}. If there is not much heterogeneity (i.e., if $a$ is small), then the multilevel scheme is able to achieve a significant speedup of over 100. As the heterogeneity increases, the speedup decreases, but even for very heterogeneous backgrounds ($a = 10$, where the parameters change by multiple orders of magnitude over the domain), we are still able to achieve a speedup of around 2x. We note that the 1-Wasserstein error increases slightly with increasing heterogeneity, which may contradict our claim that the multilevel scheme removes most of the bias. However, this is due to increased variance---we show the error of a single run here, not the true bias. As the heterogeneity increases, the distribution also becomes more peaked, resulting in a higher variance.

We note that if there is not much heterogeneity, there is little difference between using the multilevel scheme or just using a single level with a large $M$. In fact, for $a = 0.00001$, the allocation algorithm places all samples on the coarsest level, effectively reducing to a single-level scheme. The advantage of the multilevel scheme is robustness: it automatically removes the bias due to heterogeneity---if present---by correcting it with finer levels. The only remaining bias is that due to the approximation~\eqref{eq:Wl-1-approx}. On the other hand, using a single-level scheme with a large $M$ introduces heterogeneity-induced errors that can be hard to predict or control. 

We finally compare the costs of ARC-MLMC, ARC-MC, and a full kinetic simulation. We use the same $(\lambda, \mu, \sigma)$ as before, with $a = 0.1$, and set $N=512$, and again use $10^4$ particles on each level for our level selection algorithm. We first run a full reference simulation with $10^{10}$ particles. Then, for $M \in \{2^i\}_{i=2}^9$, we perform a reference ARC-MC run with $10^{10}$ particles, using the Wasserstein-1 distance to the reference distribution as a bias estimate $\eta$ for that $M$.

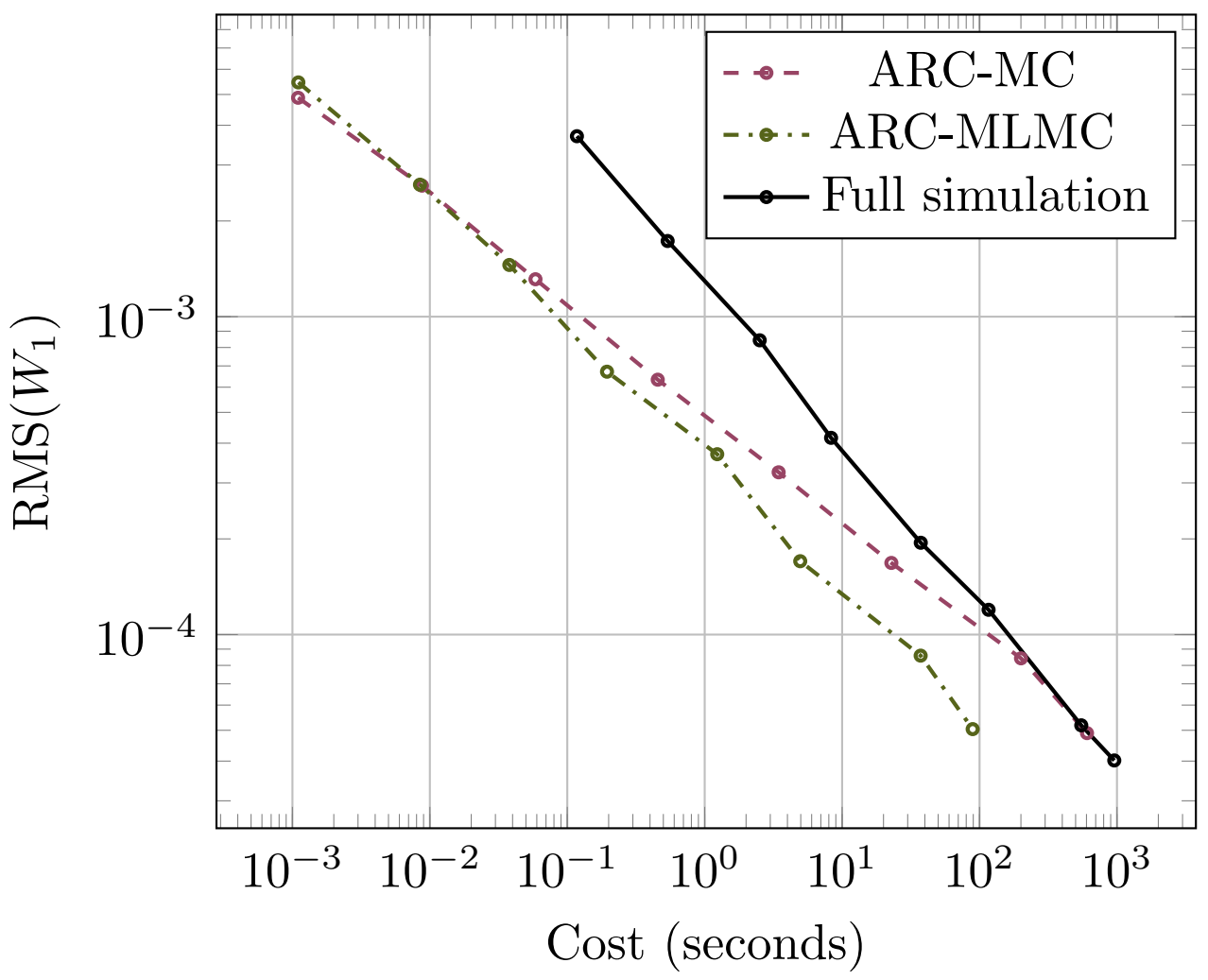
\begin{figure}[htb!]
    \centering
        \begin{tikzpicture}
            \begin{loglogaxis}[xlabel={Cost (seconds)}, ylabel={RMS($W_1$)}, grid=major]
                \addplot[winered, thick, dashed, mark=o,every mark/.append style={solid, scale=0.5}] table [x=cost_sl, y=rmse_sl, col sep=comma] {data/ml_sl_results.csv};
                \addlegendentry{ARC-MC\;\;}
                \addplot[ferngreen, thick, dashdotted, mark=o,every mark/.append style={solid, scale=0.5}] table [x=cost_ml, y=rmse_ml, col sep=comma] {data/ml_sl_results.csv};
                \addlegendentry{ARC-MLMC\;\;}
                \addplot[black, thick, mark=o,every mark/.append style={solid, scale=0.5}] table [x=cost_exact, y=rmse_exact, col sep=comma] {data/ml_sl_results.csv};
                \addlegendentry{Full simulation}
            \end{loglogaxis}

        \end{tikzpicture}

        \caption{Comparison of the cost and RMSE of the single-level ARC-MC scheme, the multilevel ARC-MLMC scheme, and the exact kinetic scheme for a test case with $a=0.1$ and $N=512$.}
        \label{fig:sl_ml_comparison}
\end{figure}

Now let $P(x) = \int_{-\infty}^x p_X(x')\,\mathrm dx'$ be the cumulative reference particle distribution. For all considered values of $M$, we use
\begin{equation}
    J = \left\lceil\frac2{\pi\eta^2} \left(\int_{-\infty}^{\infty}\sqrt{P(x)(1-P(x))}\,\mathrm dx\right)^2\right\rceil
\end{equation}
ARC-MC particles, a number chosen such that the sampling error is approximately equal to the bias---after all, for a distribution $p$ and its empirical distribution $\widetilde p^J$ based on $J$ samples,
\begin{equation}
\begin{aligned}
    \E[W_1(p, \widetilde p^J)] &= \int_{-\infty}^{\infty} \E[|P(x) - \widetilde P^J(x)|]\,\mathrm dx \approx \int_{-\infty}^{\infty} \frac1J\sqrt{\frac2\pi}\sqrt{JP(x)(1-P(x))}\,\mathrm dx\\
    &= \frac1{\sqrt{J}}\sqrt{\frac2\pi}\int_{-\infty}^{\infty}\sqrt{P(x)(1-P(x))}\,\mathrm dx.
\end{aligned}
\end{equation}
We also run a full simulation with $J$ particles and ARC-MLMC with $M_L=M$ and a target variance of
\begin{equation}
    \epsilon^2 = \frac VJ,
\end{equation}
where $V$ is the maximum variance of ARC-MC samples with the chosen $M$ over all bins in the domain. All of these set-ups are executed 30 times, and we report the root-mean-square Wasserstein-1 error to the reference distribution in Figure~\ref{fig:sl_ml_comparison}. We see that ARC-MC is significantly cheaper than the full simulation at low accuracies, but the two converge as the required accuracy increases due to the need for lower $M$ values to reduce bias. ARC-MLMC, on the other hand, is able to mostly use high-$M$ simulations, even at high accuracies, and thus remains cheaper than full simulations. If we would increase the heterogeneity parameter $a$, we expect the performance graphs to lie more closely together; if we would decrease it, they would lie further apart.

\section{Conclusions and limitations}\label{sec:conclusion}

We have presented ARC-MC, a new Monte Carlo scheme for simulating linear kinetic transport equations. Numerical experiments indicate that ARC-MC is significantly more accurate than KDMC, making it a promising method worthy of further study. We have also presented a multilevel version of ARC-MC, called ARC-MLMC, which is often able to achieve significant speedups over the exact kinetic scheme, even in highly heterogeneous backgrounds. When the required accuracy is high, ARC-MLMC is also significantly cheaper than single-level ARC-MC.

We would also like to note certain limitations of our work. First, ARC-MC, in its current form, cannot yet be used for realistic simulations, as we have yet to implement boundary conditions and a way to estimate quantities of interest other than the final distribution. We are hopeful that techniques similar to those used for KDMC in \cite{mortier2022estimation} and \cite{steel2025fluid} can be used to extend ARC-MC to these scenarios. Second, we have only considered a 1D test case with nonelastic collisions in our experiments. Additionally, we have only compared ARC-MC to KDMC, which has also only been applied to simple scenarios. While the experiments in this paper are a strong indication that the scheme is highly promising, we must advise caution in generalizing these results until further experiments are performed.

\section*{Use of AI-generated content}

GitHub Copilot was used to assist with the writing of the code that performs the numerical experiments. Anthropic's Claude was used to review the manuscript before submission, which identified several typos, omissions, and small errors. The authors verified all suggestions made by Copilot and Claude and take full responsibility for the final experiments and manuscript.

\section*{Acknowledgements}

We are grateful to Giovanni Samaey for his aid in funding acquisition and for his useful comments on earlier versions of the manuscript.

The resources and services used in this work were provided by the VSC (Flemish Supercomputer Center), funded by the Research Foundation - Flanders (FWO) and the Flemish Government.

This work has been carried out within the framework of the EUROfusion Consortium, funded by the European Union
via the Euratom Research and Training Programme (Grant Agreement No 101052200 — EUROfusion). The views
and opinions expressed herein do not necessarily reflect those of the European Commission. 

Our work was partially funded by the Research Foundation -- Flanders (FWO) under grant 1169725N.

\printbibliography

\end{document}